\documentclass[11pt,reqno]{amsart}
\usepackage[T1]{fontenc}
\usepackage{lmodern,amsmath,amssymb,amsthm,microtype}
\usepackage[letterpaper,top=0.85in,bottom=0.83in,left=1.08in,right=1.08in]{geometry}
\usepackage{pgfplots}
\usetikzlibrary{decorations.markings}
\pgfplotsset{compat=1.18,order diagram/.style={
 width=0.93\textwidth,height=2.45in,
 xmin=0,xmax=1.06,ymin=0,
 axis lines=left,axis line style={->},y axis line style={draw=none},
 xlabel={$1/p$},ylabel={$\delta$},
 xlabel style={at={(axis description cs:1,0)},anchor=west,xshift=3pt},
 ylabel style={at={(axis description cs:0,1)},anchor=south,rotate=-90},
 tick align=outside,tick label style={font=\small},
 clip=false,enlargelimits=false},
 included/.style={blue!65!black,thick},
 weak only/.style={blue!70!black,line width=1.05pt,dash pattern=on 3pt off 1.8pt},
 weak ends/.style={only marks,mark=*,mark size=2.65pt,
  mark options={solid,fill=white,draw=blue!70!black,line width=1.05pt}},
 omitted/.style={red!65!black,thick,dashed},
 open ends/.style={only marks,mark=*,mark size=2.5pt,
  mark options={solid,fill=white,draw=red!65!black,thick}}}
\usepackage[hidelinks]{hyperref}
\hypersetup{pdftitle={Bochner–Riesz means and the Lusin conjecture on closed manifolds}}
\numberwithin{equation}{section}
\newtheorem{theorem}{Theorem}[section]
\newtheorem{proposition}[theorem]{Proposition}
\newtheorem{lemma}[theorem]{Lemma}
\newcommand{\R}{\mathbb R}
\newcommand{\Z}{\mathbb Z}
\newcommand{\ii}{\mathrm{i}}
\newcommand{\eps}{\varepsilon}
\newcommand{\D}{\mathcal D}
\newcommand{\T}{\mathcal T}
\newcommand{\A}{\mathcal A}
\newcommand{\W}{\mathcal W}
\newcommand{\Q}{\mathcal Q}
\newcommand{\cR}{\mathcal R}
\newcommand{\supp}{\operatorname{supp}}
\newcommand{\sgn}{\operatorname{sgn}}
\newcommand{\e}{\mathbf e}
\newcommand{\Ls}{\mathcal L_s}
\newcommand{\smallo}{O(\Lambda^{-\infty})}
\title[Bochner--Riesz means and the Lusin conjecture]{Bochner--Riesz means and the Lusin conjecture\\
on closed manifolds}
\author[C. Zhang]{Cheng Zhang}
\address{Yau Mathematical Sciences Center, Tsinghua University, Beijing 100084, P.R. China}
\email{czhang98@tsinghua.edu.cn}
\DeclareMicrotypeSet[expansion]{brtext}{encoding=T1,size={normalsize,small,large,Large}}
\UseMicrotypeSet[expansion]{brtext}
\date{}
\begin{document}
\raggedbottom
\begin{abstract}
For each $n\ge2$ and $1\le p\le\infty$, we determine the optimal
ranges of $\delta$ for which the strong and weak type $(p,p)$
estimates for Bochner--Riesz means and maximal Bochner--Riesz means
of order $\delta$ hold on every smooth closed Riemannian $n$-manifold.
We also disprove the Lusin conjecture on general smooth closed manifolds,
even for metrics arbitrarily close to the flat metric on $\mathbb T^n$
in the $C^\infty$ topology.
\end{abstract}
\maketitle

\section{Introduction}
Let $(M,g)$ be a smooth closed Riemannian manifold of dimension
$n\ge2$ with volume measure $dV_g$. Let $P=\sqrt{-\Delta_g}$,
where $\Delta_g$ is the Laplace--Beltrami operator.
Choose an orthonormal basis $(e_j)_{j\ge0}$ of $L^2(M,dV_g)$ with
\[
 Pe_j=\lambda_j e_j,\qquad 0=\lambda_0\le\lambda_1\le\cdots .
\]
Write $\langle u,v\rangle=\int_M u\bar v\,dV_g$, $V_g(E)=\int_E dV_g$
and $\mathbb T=\R/\mathbb Z$. We write $\|\cdot\|_p$ for the
$L^p$ norm, $\mathbf1_E$ for the indicator of $E$ and $|E|$ for
Lebesgue measure, surface measure or cardinality. Let $d_g$ denote geodesic distance
and $B(x,r)$ the ball of radius $r$ centered at $x$.
For $\delta\ge0$ let $F_\delta(v)=(1-v^2)_+^\delta$, with
$x_+=\max\{x,0\}$ and $x_+^0=\mathbf1_{\{x>0\}}$.
The Bochner--Riesz means of order $\delta$ are
\begin{equation}\label{eq:BR}
 B_R^\delta f=F_\delta(P/R)f
 =\sum_{\lambda_j<R}(1-\lambda_j^2/R^2)^\delta
       \langle f,e_j\rangle e_j,\qquad R>0 .
\end{equation}
Write $B_R^\delta(g)$ to specify the metric, $T(x,y)$ for the
kernel of $T$ and $\|T\|_{p\to q}$ for its $L^p\to L^q$ norm.
For $p<\infty$ write $\|u\|_{p,\infty}=\sup_{a>0}a V_g\{|u|>a\}^{1/p}$
for the weak $L^p$ quasi-norm. Set $L^{\infty,\infty}=L^\infty$.
Write $A\lesssim B$ if $A\le CB$ independently of the radius and the
input, and $A\approx B$ if also $B\lesssim A$.
Constants may depend on $(M,g)$, $p$ and $\delta$.

For $1\le p\le\infty$, the \emph{Bochner--Riesz problem} asks which
orders $\delta$ give
\begin{equation}\label{eq:conjecture}
 \sup_{R>0}\|B_R^\delta\|_{p\to p}<\infty.
\end{equation}
For $p<\infty$, \eqref{eq:conjecture} is equivalent to $B_R^\delta f\to f$
in $L^p$ as $R\to\infty$ for every $f\in L^p(M)$ by density of finite
spectral sums and the Banach--Steinhaus theorem.
For $p=\infty$ the corresponding assertion is uniform convergence
for every $f\in C(M)$.

The \emph{maximal Bochner--Riesz problem} asks for which $\delta$ the
maximal Bochner--Riesz means satisfy
\begin{equation}\label{eq:maximal-bound}
 B_*^\delta f(x)=\sup_{R>0}|B_R^\delta f(x)|,\qquad
 \|B_*^\delta f\|_p\lesssim\|f\|_p .
\end{equation}
For $1\le p<\infty$, even weak type $(p,p)$ in \eqref{eq:maximal-bound}
implies $B_R^\delta f\to f$ almost everywhere for every $f\in L^p(M)$
by density of finite spectral sums.

The \emph{Lusin conjecture} on $(M,g)$ asserts that every $f\in L^2(M)$ satisfies
\[
 B_R^0f\to f\qquad\text{almost everywhere as }R\to\infty.
\]

For $1\le p\le\infty$ let $1/p+1/p'=1$ and
\begin{align}
 h_p&=\Big|\frac1p-\frac12\Big|,\qquad
 q_c=\frac{2(n+1)}{n-1},\qquad q_c'=\frac{2(n+1)}{n+3},
 \label{eq:indices}\\
 \delta_n(p)&=\max\{nh_p-\tfrac12,0\},\qquad
 \sigma_n(p)=\tfrac{n-1}{2}h_p .
 \label{eq:two-orders}
\end{align}
For $1\le p<2$ also let
\begin{equation}\label{eq:main-small}
 \delta_n^*(p)=
 \begin{cases}
  \max\{5h_p/4,\,2h_p-1/6\},& n=2,\\
  nh_p,& n\ge3 .
 \end{cases}
\end{equation}
For $p\ne2$, $\delta_n(p)\ge\sigma_n(p)$ precisely when
\begin{equation}\label{eq:sogge-range}
 p\in[1,q_c']\cup[q_c,\infty].
\end{equation}

For the class of smooth closed manifolds, we determine the sharp ranges
of $\delta$ for both Bochner--Riesz problems and disprove the Lusin conjecture.

\begin{theorem}\label{th:main}
Let $n\ge2$ and $\delta\ge0$. The following ranges are necessary and
sufficient for the estimates to hold on every smooth closed $n$-manifold.
\[
 \begin{alignedat}{3}
 \textup{(i)}\quad &1\le p\le\infty, &\quad
 &\eqref{eq:conjecture}
 &\quad\Longleftrightarrow\quad &
 \begin{cases}
  \delta\ge\sigma_n(p), & q_c'<p<q_c,\\
  \delta>\delta_n(p), & p\le q_c'\ \text{or}\ p\ge q_c,
 \end{cases}\\[6pt]
 \textup{(ii)}\quad &2<p\le\infty, &\quad
 &\eqref{eq:maximal-bound}
 &\quad\Longleftrightarrow\quad &
 \begin{cases}
  \delta\ge\sigma_n(p), & 2<p<q_c,\\
  \delta>\delta_n(p), & q_c\le p\le\infty,
 \end{cases}\\[6pt]
 \textup{(iii)}\quad &1<p<2, &\quad
 &\eqref{eq:maximal-bound}
 &\quad\Longleftrightarrow\quad &
 \delta\ge\delta_n^*(p),\\[6pt]
 \textup{(iv)}\quad &p=2, &\quad
 &\eqref{eq:maximal-bound}
 &\quad\Longleftrightarrow\quad &\delta>0 .
 \end{alignedat}
\]
At $p=1$, \eqref{eq:maximal-bound} fails on every closed
$n$-manifold for all $\delta\ge0$.

\smallskip
\noindent\textup{(v)} For $1\le p<\infty$, weak type changes only the following two ranges.
\[
 \begin{alignedat}{3}
 &1\le p\le q_c', &\qquad
 &\sup_{R>0}\|B_R^\delta\|_{L^p\to L^{p,\infty}}<\infty
 &\quad\Longleftrightarrow\quad &\delta\ge\delta_n(p),\\
 &p=1, &&
 \|B_*^\delta\|_{L^1\to L^{1,\infty}}<\infty
 &\quad\Longleftrightarrow\quad &
 \delta\ge\delta_n^*(1).
 \end{alignedat}
\]
For $q_c\le p<\infty$ and $\delta=\delta_n(p)$, both weak bounds fail
on every closed $n$-manifold.

\smallskip
\noindent\textup{(vi)} Every $C^\infty$ neighborhood of the flat metric on $\mathbb T^n$
contains a metric $g$ for which some real $f\in L^2(\mathbb T^n,g)$ satisfies
\begin{equation}\label{eq:l2-counterexample}
 V_g\{x:\limsup_{R\to\infty}|B_R^0f(x)|=\infty\}>0 .
\end{equation}
Hence $B_R^0 f$ does not converge almost everywhere to $f$ as $R\to\infty$.
\end{theorem}

\subsection{Results on closed manifolds}
Figures~\ref{fig:orders} and~\ref{fig:maximal-orders} show the ranges for all
smooth closed $n$-manifolds. Solid blue lines and filled blue circles indicate
strong type. Dashed blue lines and open blue circles indicate weak type only.
Dashed red lines and open red circles indicate failure of weak type on
some closed $n$-manifold.

\begin{figure}[p]
\centering
{\small
\tikz[baseline=-.55ex]{\draw[blue!65!black,thick] (0,0)--(.88,0);
 \fill[blue!65!black] (.44,0) circle (2.5pt);}\enspace Strong type
\qquad
\tikz[baseline=-.55ex]{\draw[blue!70!black,line width=1.05pt,dash pattern=on 3pt off 1.8pt] (0,0)--(.88,0);
 \draw[blue!70!black,fill=white,line width=1.05pt] (.44,0) circle (2.65pt);}\enspace Weak type only
\qquad
\tikz[baseline=-.55ex]{\draw[red!65!black,thick,dashed] (0,0)--(.88,0);
 \draw[red!65!black,fill=white,thick] (.44,0) circle (2.5pt);}\enspace No weak type\par}
\medskip
\begin{tikzpicture}[trim axis left,trim axis right]
\begin{axis}[
 order diagram,ymax=1.2,
 xtick={0,0.25,0.5,0.75,1},
 xticklabels={$0$,$\frac1{q_c}$,$\frac12$,$\frac1{q_c'}$,$1$},
 ytick={0.25,1},
 yticklabels={$\frac{n-1}{2(n+1)}$,$\frac{n-1}{2}$}]
\path[fill=red!9,draw=none]
 (axis cs:0,0)--(axis cs:0,1)--(axis cs:0.25,0.25)
 --(axis cs:0.5,0)--(axis cs:0.75,0.25)--(axis cs:1,1)
 --(axis cs:1,0)--cycle;
\path[fill=blue!10,draw=none]
 (axis cs:0,1)--(axis cs:0.25,0.25)--(axis cs:0.5,0)
 --(axis cs:0.75,0.25)--(axis cs:1,1)--(axis cs:1,1.16)
 --(axis cs:0,1.16)--cycle;
\addplot[omitted,line width=1.05pt] coordinates {(0,0)(0,1)};
\addplot[included,line width=1.05pt] coordinates {(0,1)(0,1.16)};
\draw[black,->,>=stealth] (axis cs:0,1.16)--(axis cs:0,1.2);
\addplot[omitted] coordinates {(1,0)(1,1)};
\addplot[included] coordinates {(1,1)(1,1.16)};
\addplot[omitted] coordinates {(0,1)(0.25,0.25)};
\addplot[weak only] coordinates {(0.75,0.25)(1,1)};
\addplot[included] coordinates {(0.25,0.25)(0.5,0)(0.75,0.25)};
\addplot[open ends] coordinates {(0,1)(0.25,0.25)};
\addplot[weak ends] coordinates {(0.75,0.25)(1,1)};
\addplot[only marks,mark=*,mark size=2.5pt,blue!65!black]
 coordinates {(0.5,0)};
\node[font=\scriptsize,anchor=south west] at (axis cs:0.12,0.70)
 {$\delta=\delta_n(p)$};
\node[font=\scriptsize,anchor=south] at (axis cs:0.39,0.19)
 {$\delta=\sigma_n(p)$};
\node[font=\scriptsize,anchor=south east] at (axis cs:0.88,0.70)
 {$\delta=\delta_n(p)$};
\node[font=\scriptsize,anchor=south] at (axis cs:0.61,0.19)
 {$\delta=\sigma_n(p)$};
\end{axis}
\end{tikzpicture}
\caption{Bochner--Riesz means.}
\label{fig:orders}

\par\bigskip
\begin{tikzpicture}[trim axis left,trim axis right]
\begin{axis}[
 order diagram,ymax=1.92,
 title={(a) $n\ge3$},title style={font=\small,yshift=2pt},
 xtick={0,0.25,0.5,1},
 xticklabels={$0$,$\frac1{q_c}$,$\frac12$,$1$},
 ytick={0.25,1,1.5},
 yticklabels={$\frac{n-1}{2(n+1)}$,$\frac{n-1}{2}$,$\frac n2$}]
\path[fill=red!9,draw=none]
 (axis cs:0,0)--(axis cs:0,1)--(axis cs:0.25,0.25)
 --(axis cs:0.5,0)--(axis cs:1,1.5)--(axis cs:1,0)--cycle;
\path[fill=blue!10,draw=none]
 (axis cs:0,1)--(axis cs:0.25,0.25)--(axis cs:0.5,0)
 --(axis cs:1,1.5)--(axis cs:1,1.88)--(axis cs:0,1.88)--cycle;
\addplot[omitted,line width=1.05pt] coordinates {(0,0)(0,1)};
\addplot[included,line width=1.05pt] coordinates {(0,1)(0,1.88)};
\draw[black,->,>=stealth] (axis cs:0,1.88)--(axis cs:0,1.92);
\addplot[omitted] coordinates {(0,1)(0.25,0.25)};
\addplot[included] coordinates {(0.25,0.25)(0.5,0)};
\addplot[included] coordinates {(0.5,0)(1,1.5)};
\draw[red!65!black,thick,dashed] (axis cs:1,0)--(axis cs:1,1.5);
\addplot[weak only] coordinates {(1,1.5)(1,1.88)};
\addplot[open ends] coordinates {(0,1)(0.25,0.25)(0.5,0)};
\addplot[weak ends] coordinates {(1,1.5)};
\node[font=\scriptsize,anchor=east] at (axis cs:0.925,1.36)
 {$\delta=nh_p$};
\node[font=\scriptsize,anchor=south west] at (axis cs:0.12,0.70)
 {$\delta=\delta_n(p)$};
\node[font=\scriptsize,anchor=south] at (axis cs:0.39,0.19)
 {$\delta=\sigma_n(p)$};
\end{axis}
\end{tikzpicture}

\vspace{9pt}
\begin{tikzpicture}[trim axis left,trim axis right]
\begin{axis}[
 order diagram,ymax=1.09,
 title={(b) $n=2$},title style={font=\small,yshift=2pt},
 xtick={0,0.1666667,0.5,0.7222222,1},
 xticklabels={$0$,$\frac16$,$\frac12$,$\frac{13}{18}$,$1$},
 ytick={0.1666667,0.5,0.8333333},
 yticklabels={$\frac16$,$\frac12$,$\frac56$}]
\path[fill=red!9,draw=none]
 (axis cs:0,0)--(axis cs:0,0.5)--(axis cs:0.1666667,0.1666667)
 --(axis cs:0.5,0)--(axis cs:0.7222222,0.2777778)
 --(axis cs:1,0.8333333)--(axis cs:1,0)--cycle;
\path[fill=blue!10,draw=none]
 (axis cs:0,0.5)--(axis cs:0.1666667,0.1666667)--(axis cs:0.5,0)
 --(axis cs:0.7222222,0.2777778)--(axis cs:1,0.8333333)
 --(axis cs:1,1.06)--(axis cs:0,1.06)--cycle;
\addplot[omitted,line width=1.05pt] coordinates {(0,0)(0,0.5)};
\addplot[included,line width=1.05pt] coordinates {(0,0.5)(0,1.06)};
\draw[black,->,>=stealth] (axis cs:0,1.06)--(axis cs:0,1.09);
\addplot[omitted]
 coordinates {(0,0.5)(0.1666667,0.1666667)};
\addplot[included]
 coordinates {(0.1666667,0.1666667)(0.5,0)};
\addplot[included]
 coordinates {(0.5,0)(0.7222222,0.2777778)(1,0.8333333)};
\draw[red!65!black,thick,dashed] (axis cs:1,0)--(axis cs:1,0.8333333);
\addplot[weak only] coordinates {(1,0.8333333)(1,1.06)};
\addplot[open ends] coordinates {(0,0.5)(0.1666667,0.1666667)(0.5,0)};
\addplot[weak ends] coordinates {(1,0.8333333)};
\addplot[only marks,mark=*,mark size=2.5pt,blue!65!black]
 coordinates {(0.7222222,0.2777778)};
\node[font=\scriptsize,anchor=south west] at (axis cs:0.075,0.375)
 {$\delta=\delta_2(p)$};
\node[font=\scriptsize,anchor=south] at (axis cs:0.335,0.115)
 {$\delta=\sigma_2(p)$};
\node[font=\scriptsize,anchor=south east] at (axis cs:0.65,0.20)
 {$\delta=5h_p/4$};
\draw[black!55,thin] (axis cs:0.65,0.195)--(axis cs:0.65,0.1875);
\node[font=\scriptsize,anchor=south east] at (axis cs:0.89,0.64)
 {$\delta=2h_p-1/6$};
\end{axis}
\end{tikzpicture}
\caption{Maximal Bochner--Riesz means.}
\label{fig:maximal-orders}
\end{figure}

For $p\ne2$ the Bochner--Riesz conjecture predicts \eqref{eq:conjecture}
for every $\delta>\delta_n(p)$ \cite[(11.30)--(11.32)]{Lectures}
\cite[Conjecture~2.12]{Miao}.
Sogge \cite{Sogge87} proved this in the range \eqref{eq:sogge-range}
on every smooth closed manifold.
At $\delta=\delta_n(p)$ the weak type $(p,p)$ estimate independent of $R$
was proved by Christ and Sogge \cite{CS} for $p=1$,
by Colzani and Travaglini \cite{CT} and Seeger \cite{Seeger}
for $1<p<q_c'$, and by Tao
\cite[Theorem~1.2 and Corollary~1.3]{Tao} for $p=q_c'$.
At the dual exponents $q_c\le p<\infty$ the weak bound fails on
every closed manifold by Proposition~\ref{prop:critical-test}.

Sogge \cite[Sec.~11.4, p.~348]{Lectures} pointed to the examples
of Bourgain \cite{Bourgain91} and Minicozzi and Sogge \cite{MS}
for oscillatory integrals as evidence against the conjecture in
dimensions $n>2$. For $q_c'<p<q_c$, $p\ne2$, Theorem~\ref{th:main}(i),
Proposition~\ref{prop:hyp-lower} and duality give the sharp order
$\sigma_n(p)>\delta_n(p)$ on each closed hyperbolic manifold.
Thus \eqref{eq:sogge-range} is optimal away from $p=2$ in every dimension.
On the round sphere, Theorem~\ref{th:sphere} in Appendix~\ref{app:sphere}
deduces \eqref{eq:conjecture} for $\delta>\delta_n(p)$ from \eqref{eq:euclwave}.

Chen, Lee, Sikora and Yan \cite[Corollaries~3.3 and~6.1]{CLSY}
proved \eqref{eq:maximal-bound} for $p=2$ and $q_c\le p<\infty$
when $\delta>\delta_n(p)$. For $2<p<q_c$, Theorem~\ref{th:main}(ii)
gives the endpoint $\delta=\sigma_n(p)$, sharp on each closed hyperbolic
manifold since $|B_R^\delta f|\le B_*^\delta f$.

For $1<p<2$ and $\delta>nh_p$, \eqref{eq:maximal-bound} follows
by separating $\ker P$ and inserting the imaginary power bound of Sikora and Wright
\cite[Theorem~1, (5), and p.~1753]{SW} into the Mellin argument of
Alexopoulos and Lohou\'e \cite[(15)--(16)]{AL}.
Theorem~\ref{th:main}(iii) gives the sharp endpoint $\delta=\delta_n^*(p)$.
At $p=1$, Hebisch \cite[Theorems~(2.4) and~(8.1)]{Hebisch}
proved weak type $(1,1)$ for $B_*^\delta$ when $\delta>n/2$. Theorem~\ref{th:main}(v) includes the sharp
endpoints $n/2$ for $n\ge3$ and $5/6$ for $n=2$.

On closed manifolds, Meaney \cite{Meaney} proved almost everywhere convergence of
$B_R^0 f$ for $f$ in the Sobolev space $H^s(M)$, $s>0$. Mikhailets and Murach \cite{MM}
showed that $\log(2+P)f\in L^2(M)$ suffices. For arbitrary
$L^2$ data every positive order gives almost everywhere convergence
by \cite[Corollary~3.3]{CLSY} and density.
Theorem~\ref{th:main}(vi) disproves the Lusin conjecture by showing that
$B_R^0 f$ need not converge almost everywhere for $f\in L^2(M)$.

\subsection{The Euclidean version}
On $\R^m$ let
\[
 \mathrm{i}=\sqrt{-1},\quad \widehat f(\xi)=\int_{\R^m}e^{-\mathrm{i}x\cdot\xi}f(x)\,dx,\qquad
 \mathcal F f=(2\pi)^{-m/2}\widehat f.
\]
Subscripts on $\mathcal F$ indicate the variables. On $\R^n$ let
$D=\sqrt{-\Delta_{\R^n}}$ and $B_R^\delta=F_\delta(D/R)$.

Carleson \cite{Carleson} proved the classical Lusin conjecture \cite{Lusin}
on almost everywhere convergence of Fourier series in $L^2(\mathbb T)$.
Hunt \cite{Hunt} extended it to $L^p(\mathbb T)$ for $p>1$.
For $n\ge2$ the Lusin conjecture remains open on $\R^n$ and on the flat torus
$\mathbb T^n$. Each version is equivalent to weak type $(2,2)$ of $B_*^0$ on
either space \cite{Bochner,Stein61,Rubio,KT,GrafClassical}.
For $f\in L^2(\R^n)$, $B_R^0f\to f$ almost everywhere along dyadic radii
\cite{CRV} and along all radii on open sets where $f=0$ \cite[Theorem~1]{CarberySoria}.
For periodic localization see \cite{Ashurov}.

For $\delta>0$ the Bochner--Riesz conjecture
\cite[(0.3), pp.~1, 11]{Hormander73} and its maximal version
\cite{Lee04} predict
\[
 \begin{alignedat}{3}
 &\eqref{eq:conjecture}   &&\ \Longleftrightarrow\quad
 \delta>\delta_n(p), &\qquad &1\le p\le\infty,\\
 &\eqref{eq:maximal-bound}&&\ \Longleftrightarrow\quad
 \delta>\delta_n(p), &&2\le p\le\infty.
 \end{alignedat}
\]
The ball multiplier is bounded only for $p=2$ \cite{Fefferman}.
Carleson and Sj\"olin \cite{CarlesonSjolin} proved the Bochner--Riesz
conjecture in the plane. See also \cite{Fefferman73}.
In higher dimensions the Stein--Tomas restriction theorem gives the range
\eqref{eq:sogge-range} for Bochner--Riesz means \cite[Secs.~2.2--2.3]{FICA}. For improvements
see \cite{BourgainBes,BourgainBR,BG,GHI,Lee04,Tao03,WuBR}.
For the maximal Bochner--Riesz means see \cite{Carbery,Christ85,Lee04,LRS,Seeger86,Stein58}
and for square functions see \cite{GJW,GOW,Lee18}.
Carbery, Rubio de Francia and Vega \cite{CRV} proved almost everywhere
convergence for $2\le p<\infty$ and $\delta>\delta_n(p)$.

Sogge's local smoothing conjecture \eqref{eq:euclwave} \cite{Sogge91}
implies both conjectures \cite[Propositions~39 and~40]{BHS}.
For earlier local smoothing estimates see \cite{BDcone,GWZcone,Wolff}.
The preprint \cite[Theorems~1.1 and~10.1]{EuclWave} gives
\eqref{eq:euclwave}, \eqref{eq:conjecture} for $1\le p\le\infty$
and \eqref{eq:maximal-bound} for $2\le p<\infty$ in the stated ranges.
The maximal bound transfers to $\mathbb T^n$ \cite{KT}.

For $1<p<2$, the conjectured strong bound for $B_*^\delta$
\cite[Conjecture~1.2]{LiWu} is
\[
 \delta>\max\Big\{0,\frac{2n-1}{2p}-\frac n2\Big\}
 \quad\Longrightarrow\quad\eqref{eq:maximal-bound}.
\]
Tao \cite[Proposition~5.1 and Conjecture~5.2]{Tao98} proved necessity of
the non-strict inequality and conjectured weak type at the positive
critical order. Li and Wu \cite[Theorem~1.3]{LiWu} proved the strong bound
for $5/3\le p<2$ in the plane. The full range remains open for $1<p<5/3$
in the plane and $1<p<2$ in higher dimensions, as does the weak endpoint
in general. See \cite{GanWu,Kim,LiWu20,Tao02}.

\subsection{Outline of the proof}
Section~\ref{sec:main-proof} combines the upper and lower bounds to determine
the sharp orders for strong and weak type.
Section~\ref{sec:maximal} proves the maximal estimates and uses rescaling
to establish failure of weak type at the critical order.
Section~\ref{sec:hyperbolic} uses translations in hyperbolic space to obtain
a sharp lower bound on the summability order.
Section~\ref{sec:lowp} proves the remaining lower bounds by constructing
approximate solutions of the Helmholtz equation on a closed manifold.
Section~\ref{sec:l2} disproves the Lusin conjecture for metrics arbitrarily
close to the flat metric on the torus.
Appendix~\ref{app:sphere} deduces the Bochner--Riesz conjecture on the
round sphere from Euclidean local smoothing.
\subsection*{Acknowledgments} The authors are partially supported by National Key R\&D Program of China
2024YFA1015300 and NSFC Grant 12371097
\section{Proof of Theorem~\ref{th:main}(i)--(v)}\label{sec:main-proof}
We first use part (vi) of Theorem~\ref{th:main} to prove parts (i)--(v).
Section~\ref{sec:l2} gives an independent proof of (vi).

For $\delta>\alpha\ge0$ the beta integral gives
\begin{equation}\label{eq:order-monotone}
 B_R^\delta
 =\frac{\int_0^1 t^\alpha(1-t)^{\delta-\alpha-1}B_{R\sqrt t}^\alpha\,dt}
        {\int_0^1 t^\alpha(1-t)^{\delta-\alpha-1}\,dt},
 \qquad B_*^\delta f\le B_*^\alpha f .
\end{equation}

\begin{proposition}\label{prop:max-inner}
On every smooth closed $n$-manifold, \eqref{eq:maximal-bound} holds
at $\delta=\delta_n^*(p)$ for $1<p<2$ and at $\delta=\sigma_n(p)$ for
$2<p<q_c$. For $p=2$ or $q_c\le p\le\infty$ it holds whenever
$\delta>\delta_n(p)$. At $p=1$, $B_*^{\delta_n^*(1)}$ is of weak type $(1,1)$.
\end{proposition}

\begin{proposition}\label{prop:hyp-lower}
On every closed hyperbolic $n$-manifold, \eqref{eq:conjecture}
implies $\delta\ge\sigma_n(p)$ for $2<p<q_c$.
\end{proposition}

\begin{proposition}\label{prop:lowp}
Let $1<p<2$. If $B_*^\delta$ is of weak type $(p,p)$ on every smooth
closed $n$-manifold, then $\delta\ge\delta_n^*(p)$.
\end{proposition}

\begin{proposition}\label{prop:critical-test}
On every smooth closed $n$-manifold, for $q_c\le p\le\infty$,
\begin{equation}\label{eq:critical-test}
 \sup_{R>0}\|B_R^{\delta_n(p)}\|_{L^p\to L^{p,\infty}}=\infty .
\end{equation}
\end{proposition}

\begin{proof}[Proof of Theorem~\ref{th:main}\textup{(i)--(iv)}]
For sufficiency in (ii)--(iv) use Proposition~\ref{prop:max-inner} and
\eqref{eq:order-monotone}. For (i) use the spectral theorem at $p=2$
and otherwise (ii) and duality,
\begin{equation}\label{eq:BR-duality}
 \sup_R\|B_R^\delta\|_{p'\to p'}
 =\sup_R\|B_R^\delta\|_{p\to p}
 \le\|B_*^\delta\|_{p\to p}.
\end{equation}

For $q_c'<p<q_c$, $p\ne2$, Proposition~\ref{prop:hyp-lower} and
\eqref{eq:BR-duality} force $\delta\ge\sigma_n(p)$ in (i) and (ii).
In \eqref{eq:sogge-range}, Proposition~\ref{prop:critical-test},
\eqref{eq:order-monotone} and duality force $\delta>\delta_n(p)$.

Proposition~\ref{prop:lowp} gives necessity in (iii).
Part (vi) excludes $\delta=0$ for the maximal estimates at $p=2$ in (iv) and (v).

Finally, if \eqref{eq:maximal-bound} held for $p=1$, testing on a
nonnegative approximate identity of mass one at $y$ and applying Fatou
would give $G_y=\sup_R|B_R^\delta(\cdot,y)|\in L^1(M)$.
For smooth $\phi\ge0$, kernel symmetry and spectral convergence
in $H^s(M)\subset C(M)$, $s>n/2$, give
\[
 \phi(y)=\lim_{R\to\infty} B_R^\delta\phi(y)\le\int_M G_y\phi\,dV_g .
\]
Let $0\le\phi\le1$ decrease to $\mathbf1_{\{y\}}$ to obtain a contradiction.
\end{proof}

\begin{proof}[Proof of Theorem~\ref{th:main}\textup{(v)}]
For $1\le p\le q_c'$, apply \cite[Proposition~8.2]{COSY} to $-\Delta_g$
to obtain weak type $(p,p)$ for \eqref{eq:BR} at $\delta=\delta_n(p)$.
The wave equation has finite propagation speed, and the required $L^p\to L^{p'}$ spectral cluster
estimate follows by $TT^*$ from \cite[Sec.~5.1]{FICA}.
For $B_*^\delta$ at $p=1$ use Proposition~\ref{prop:max-inner} and
\eqref{eq:order-monotone}. All other positive bounds follow from strong type.

Conversely, either weak bound at $p\ne2$ on every closed $n$-manifold gives strong bounds for
$B_R^\delta$ at all intermediate exponents between $p$ and $2$
by interpolation with the $L^2$ contraction. Taking limits in (i) gives
$\delta\ge\max\{\sigma_n(p),\delta_n(p)\}$.
Proposition~\ref{prop:critical-test} excludes equality for $p\ge q_c$.
For the maximal operator use Proposition~\ref{prop:lowp} when $1<p<2$.
At $p=1$, interpolate weak type $(1,1)$ of $B_*^\alpha\le B_*^\delta$
with (iv) for $\alpha>\delta$. By (iii), $\alpha\ge\delta_n^*(r)$ for every $1<r<2$.
Let $r\downarrow1$ and $\alpha\downarrow\delta$.
\end{proof}

\section{Proofs of Propositions~\ref{prop:max-inner} and~\ref{prop:critical-test}}\label{sec:maximal}
Both proofs use the following Fourier asymptotics.

\subsection{The critical order}
For $\gamma\ge0$ and $|u|\ge1$,
\begin{equation}\label{eq:bessel-amplitudes}
 \widehat F_\gamma(u)=\sum_\pm e^{\pm \mathrm{i}u}b_\gamma(\pm u),\qquad
 b_\gamma(u)=\frac{2^\gamma\Gamma(1+\gamma)}{(1+\mathrm{i}u)^{1+\gamma}}
 +O(|u|^{-2-\gamma}).
\end{equation}
Indeed, split $F_\gamma$ by a smooth partition symmetric about zero.
At the left endpoint $t=1+v$ gives
$b_\gamma(u)=\int_0^\infty e^{-\mathrm{i}ut}t^\gamma h(t)\,dt$
with $h\in C_c^\infty([0,\infty))$ and $h(0)=2^\gamma$.
Replacing $h$ by $2^\gamma e^{-t}$ gives the leading term. The difference
vanishes at zero, so the error after $j$ derivatives in $u$ is
$O_j(|u|^{-2-\gamma-j})$ by direct integration up to $|u|^{-1}$ and
dyadic integration by parts beyond.

For even $\eta$ in a bounded subset of $C_c^\infty(\R)$, $\Lambda\ge1$,
$j=0,1$ and $L>0$, the functional calculus in \cite[Sec.~4.3]{FICA} gives
\begin{equation}\label{eq:smooth-kernel}
 |\nabla_y^j\eta(P/\Lambda)(x,y)|\lesssim_L \Lambda^{n+j}(1+\Lambda d_g(x,y))^{-L}.
\end{equation}
In particular, $|\eta(P/\Lambda)f|\lesssim\mathcal M f$, where $\mathcal M$
is the Hardy--Littlewood maximal operator.

\begin{proof}[Proof of Proposition~\ref{prop:critical-test}]
Let $\delta=\delta_n(p)=n/p'-(n+1)/2>0$. For $f\in C_c^\infty(\R^n)$ let
$f_R(x)=f(Rx)$ in normal coordinates at $x_0$, extended by zero for large $R$.
For even $m\in C_c^\infty((-2,2))$, the order-zero symbol seminorms of $m(\cdot/R)$
are bounded independently of $R$. By \cite[Theorem~4.3.1 and its proof]{FICA},
scaling the covector gives
\[
 m(P/R)f_R(x_0)=(2\pi)^{-n}\int_{\R^n}
 \big(m(|\xi|)+O_m((1+R|\xi|)^{-1})\big)\widehat f(\xi)\,d\xi
 \longrightarrow m(D)f(0).
\]
For $u=\mathbf1_{[0,2R]}(P)u$ use \eqref{eq:smooth-kernel} with $\eta=1$ on $[-2,2]$.
Summing over annuli gives for $q=2,p$
\[
 \|u\|_\infty\lesssim R^n\sum_{j\ge0}2^{-j(n+1)}(2^j/R)^{n/q'}\|u\|_{q,\infty}
 \lesssim R^{n/q}\|u\|_{q,\infty}.
\]
Since $R^{n/q}\|f_R\|_q\lesssim\|f\|_q$, taking $q=2$ gives
$\|m(P/R)f_R\|_\infty\lesssim\|m\|_\infty\|f\|_2$ for $\operatorname{supp}m\subset[-2,2]$.
Uniform approximation extends the limit to $F_\delta$. If \eqref{eq:critical-test} failed,
$q=p$ would give
\[
 |F_\delta(D)f(0)|=\lim_{R\to\infty}|B_R^\delta f_R(x_0)|\lesssim\|f\|_p .
\]
Thus the convolution kernel $K_\delta$ of $F_\delta(D)$ belongs to $L^{p'}$,
also for $p=\infty$ by testing on compact sets.
Slicing perpendicular to $y$ and using $\delta+(n-1)/2=n/p'-1$
in \eqref{eq:bessel-amplitudes} gives, for $r=|y|\to\infty$,
\[
 K_\delta(y)=c_{n,\delta}\widehat F_{n/p'-1}(r)
 =c\,r^{-n/p'}\big(\cos(r-\pi n/(2p'))+O(r^{-1})\big),\qquad c\ne0 .
\]
The cosine has modulus at least $1/2$ on a fixed fraction of each period.
Thus $\|K_\delta\|_{L^{p'}(B(0,L))}^{p'}\gtrsim\log L$ for large $L$, a contradiction.
\end{proof}

\subsection{Dyadic decomposition}
Take $(p,\delta)$ as in Proposition~\ref{prop:max-inner}. We keep $\delta$ fixed when interpolating.

In the rest of this section $\Lambda\ge1$ and $N\ge2$ range over powers of two. Choose even smooth cutoffs $\psi$
supported in $1/4<|v|<4$, equal to one on $1/2\le|v|\le3$, and
$\beta_0$ supported in $(-2,2)$, equal to one on $[-1,1]$. Let
$f_\Lambda=\psi(P/\Lambda)f$ and $\beta(u)=\beta_0(u)-\beta_0(2u)$.
For $\Lambda\le R\le2\Lambda$ write
\begin{equation}\label{eq:cosine-inversion}
 B_R^\delta f_\Lambda=\frac R{2\pi}\int_\R\widehat F_\delta(Rt)
       \cos(tP)f_\Lambda\,dt,\qquad
 1=\beta_0(\Lambda t)+\sum_N\beta(\Lambda t/N).
\end{equation}
Set $s=N/\Lambda$, $r=sR$. In the $N$th term of \eqref{eq:cosine-inversion}
substitute $t=su$, apply \eqref{eq:bessel-amplitudes} and reflect $u$
in the negative phase. This gives $r^{-\delta}m_r(sP)f_\Lambda$, where
\begin{equation}\label{eq:wave-amplitude}
 m_r(v)=\int e^{\mathrm{i}ru}a(r,u)\cos(uv)\,du,\qquad
 a(r,u)=\pi^{-1}r^{1+\delta}\beta(u)b_\delta(ru).
\end{equation}
Here $a=0$ off $\operatorname{supp}\beta$, and \eqref{eq:bessel-amplitudes}
with its derivative bounds gives $|\partial_r^i\partial_u^ja(r,u)|\lesssim_{i,j}r^{-i}$ for $r\ge2$.
The $\beta_0$ term and $B_R^\delta(f-f_\Lambda)$ have multipliers in a bounded
subset of $C_c^\infty$ in $P/\Lambda$, the latter since $\psi=1$ near $R/\Lambda$.
Thus \eqref{eq:smooth-kernel} gives
\begin{equation}\label{eq:dyadic-radius-br}
 \sup_{R\ge1}|B_R^\delta f|
 \lesssim\mathcal Mf+\sup_\Lambda\sum_N N^{-\delta}G_{\Lambda,N}f_\Lambda,\qquad
 G_{\Lambda,N}v=\sup_{N\le r\le2N}|m_r(sP)v| .
\end{equation}
For each $\Lambda$ the sum converges absolutely since $\delta>0$ and
$f_\Lambda$ is a finite spectral sum.

\subsection{Spectral clusters}
Take $s_0>0$ small enough for the normal charts and wave parametrix below.
For fixed $\Lambda,N$ and integers $m\ge0$, $N\le k<2N$, let
\[
 \Pi_m=\mathbf1_{[m,m+1)}(sP),\qquad
 G_kv=\sup_{k\le r\le k+1}|m_r(sP)v| .
\]
For $2\le q\le\infty$ let $\mu_q=\max\{\sigma_n(q),\delta_n(q)\}$
with $h_q,\sigma_n,\delta_n$ as in \eqref{eq:indices}--\eqref{eq:two-orders}.
For $q\ge q_c$ apply \cite[Sec.~5.1]{FICA} and Cauchy--Schwarz over the
$O(1+s^{-1})$ intervals $[j,j+1)$, $j\in\mathbb Z$, meeting $[m/s,(m+1)/s)$. Here $nh_q-\mu_q=1/2$.
Interpolating the estimate at $q_c$ with $\|\Pi_m\|_{2\to2}\le1$ gives
\begin{equation}\label{eq:cluster-norm}
 \|\Pi_m\|_{2\to q}\lesssim
 \big(1+(m+1)/s\big)^{\mu_q}(1+s^{-1})^{nh_q-\mu_q},
 \qquad 2\le q\le\infty .
\end{equation}
For $k\le r\le k+1$ and $m\le\lambda<m+1$, integration by parts in
\eqref{eq:wave-amplitude} gives
$|\partial_r^j m_r(\lambda)|\lesssim_L(1+|k-m|)^{-L}$ for $j=0,1$.
Thus the fundamental theorem of calculus and the spectral theorem give
\begin{equation}\label{eq:unit-radius}
 \|G_kv\|_q\le\int_k^{k+1}\sum_{j=0}^1\|(\partial_r^jm_r)(sP)v\|_q\,dr
 \lesssim_L\sum_m\frac{\|\Pi_m\|_{2\to q}\|\Pi_m v\|_2}{(1+|k-m|)^L}.
\end{equation}
Since $1+(m+1)/s\lesssim\Lambda(1+|k-m|)$, \eqref{eq:cluster-norm}--\eqref{eq:unit-radius} and Young's inequality give
\begin{equation}\label{eq:cluster-sum}
 \big\|(\|G_kv\|_q)_k\big\|_{\ell^a}
 \lesssim \Lambda^{\mu_q}(1+s^{-1})^{nh_q-\mu_q}
 \big\|(\|\Pi_m v\|_2)_m\big\|_{\ell^a},\qquad a=2,q .
\end{equation}
Here $G_{\Lambda,N}=\max_k G_k$ and $\Pi_m f_\Lambda=0$ for $m>4N$.
For $s<s_0$ and $a=2$ the right side is $\lesssim N^{\mu_q}s^{-nh_q}\|v\|_2$ by orthogonality.

\begin{lemma}\label{lem:long-br}
For $s\ge s_0$ and $r_p=\max\{2,p\}$,
\[
 \|G_{\Lambda,N}f_\Lambda\|_{r_p}\lesssim \Lambda^\delta\|f_\Lambda\|_p .
\]
\end{lemma}
\begin{proof}
By \eqref{eq:cluster-sum} and orthogonality the left side is
$\lesssim \Lambda^{\mu_{r_p}}\|f_\Lambda\|_2$. Use H\"older for $p\ge2$ and
$\|f_\Lambda\|_2\lesssim \Lambda^{nh_p}\|f_\Lambda\|_p$ for $p<2$, $n\ge3$, by
\eqref{eq:smooth-kernel} with a cutoff equal to one on $\operatorname{supp}\psi$.

For $n=2$, $p<2$ let $p_0=\max(p,18/13)$, $1/q=(1-3h_{p_0})/2$.
For $v\mapsto(\Pi_m v)_{m\le4N}$ interpolate the $L^2\to\ell^2(L^2)$ bound $1$
with the $L^{6/5}\to\ell^\infty(L^2)$ bound $O(\Lambda^{1/6})$ from \eqref{eq:cluster-norm} by duality, at weight $3h_{p_0}$. Then
$\|(\|\Pi_m f_\Lambda\|_2)_{m\le4N}\|_{\ell^q}\lesssim \Lambda^{h_{p_0}/2}\|f_\Lambda\|_{p_0}$.
Since $2\le q\le6$ and $\mu_q=3h_{p_0}/4$, \eqref{eq:cluster-sum} gives
\[
 \|G_{\Lambda,N}f_\Lambda\|_2\lesssim\|G_{\Lambda,N}f_\Lambda\|_q
 \lesssim \Lambda^{5h_{p_0}/4}\|f_\Lambda\|_{p_0}
 \lesssim \Lambda^{2h_p-3h_{p_0}/4}\|f_\Lambda\|_p=\Lambda^\delta\|f_\Lambda\|_p
\]
by \eqref{eq:smooth-kernel}.
\end{proof}

\subsection{Short times}
For $s<s_0$ cover $M$ by balls $B$ of radius $s$ whose concentric
triples $3B$ have bounded overlap. Since $a(r,u)=0$ for $|u|\ge2$, finite propagation
allows us to restrict the input to $3B$ on $B$.
In normal coordinates scaled by $s$, write the metric as $s^2g_s$
and let $\varrho=d_{g_s}(x,y)$. For $j=0,1$ the kernel of
$(\partial_r^jm_r)(sP)$ on $B\times3B$ is
\begin{equation}\label{eq:distance-kernel}
 s^{-n}r^{(n-1)/2}\sum_\pm e^{\pm \mathrm{i}r\varrho}
 b^\pm_{r,j}(x,y)+O(s^{-n}),
\end{equation}
where $b^\pm_{r,j}$ are supported in $1/3<\varrho<5/2$ and bounded
in every $C^l$ norm independently of $s,r$.
Apply \cite[Sec.~4.1 and proof of Lemma~5.1.3]{FICA} to \eqref{eq:wave-amplitude}
with time amplitude $(\partial_r+\mathrm{i}u)^ja(r,u)$. Let $\phi$ be the phase of
$e^{-\mathrm{i}tP}$ with $\phi(0,X,\xi)=X\cdot\xi$. At covector $(r/s)\xi$ the full phase divided by $r$ satisfies
\[
 u+s^{-1}\big(\phi(su,sx,\xi)-sy\cdot\xi\big)
 \longrightarrow u+(x-y)\cdot\xi-u|\xi|
\]
smoothly on $|\xi|\approx1$. Elsewhere and for the other sign integrate by parts in $u$.
At stationarity the geodesic from $y$ to $x$ has length $|u|=\varrho$ and
the critical value is $u$ by homogeneity. The limiting Hessian has
$(u,|\xi|)$ block of determinant $-1$ and definite angular block since
$1/2\le |u|\le2$. Thus stationary phase gives $(r/s)^nr^{-(n+1)/2}$
with constants independent of $s,r$.

For $x\in B$, \eqref{eq:distance-kernel} gives
\begin{equation}\label{eq:short-point}
 G_{\Lambda,N}f_\Lambda(x)\lesssim N^{(n-1)/2}s^{-n}\int_{3B}|f_\Lambda|\,dV_g
 \lesssim N^{(n-1)/2}\mathcal Mf(x).
\end{equation}
For the last bound sum over annuli. By $\Lambda s\ge1$ and \eqref{eq:smooth-kernel},
\[
 \int_{3B}|\psi(P/\Lambda)(y,z)|\,dV_g(y)\lesssim_L(1+d_g(x,z)/s)^{-L}
\]
by the $L^1$ bound for $d_g(x,z)\le8s$ and $d_g(y,z)\ge d_g(x,z)/2$ otherwise.

\begin{lemma}\label{lem:short-br}
For fixed $N$,
\begin{align}
 \Big\|\sup_{\Lambda:N<s_0\Lambda}G_{\Lambda,N}f_\Lambda\Big\|_p
 &\lesssim N^{(n-1)h_p}\|f\|_p &&(1<p<2),\label{eq:lowp-short}\\
 \|G_{\Lambda,N}v\|_p&\lesssim N^{\delta-\kappa}\|v\|_p
 &&(2\le p\le\infty,\ N<s_0\Lambda),\label{eq:highp-short}
\end{align}
where $\kappa=\kappa(n,p,\delta)>0$ in \eqref{eq:highp-short}.
\end{lemma}
\begin{proof}
By \eqref{eq:cluster-sum} at $q=2$,
\[
 \sum_{\Lambda:N<s_0\Lambda}\|G_{\Lambda,N}f_\Lambda\|_2^2
 \lesssim\sum_\Lambda\|f_\Lambda\|_2^2\lesssim\|f\|_2^2 .
\]
Interpolate with the weak $(1,1)$ bound from \eqref{eq:short-point} to get \eqref{eq:lowp-short}.

On $B$ restrict $v$ to $3B$ by finite propagation. For $q\ge2$, \eqref{eq:cluster-sum} and H\"older give
\[
 \|G_{\Lambda,N}v\|_{L^q(B)}
 \le\bigg(\sum_k\|G_kv\|_{L^q(B)}^2\bigg)^{1/2}
 \lesssim N^{\mu_q}s^{-nh_q}\|v\|_{L^2(3B)}
 \lesssim N^{\mu_q}\|v\|_{L^q(3B)} .
\]
For $p=2$ or $p\ge q_c$, take $q=p$ and sum over $B$ to get
\eqref{eq:highp-short} with $\kappa=\delta-\mu_p>0$.

For $2<p<q_c$ choose
\[
 \max\{p,2(n+2)/n\}<q<q_c,\qquad
 2\varepsilon=\sigma_n(q)-(n-1)/2+n/q>0 .
\]
In \eqref{eq:distance-kernel} write $x=(x',x_n)$, $y=(y',y_n)$ after a local rotation
with $|x_n-y_n|\gtrsim1$. Since $\varrho\to|x-y|$ smoothly,
\[
 |\det\partial_{x'}\partial_{y'}\varrho|
 \longrightarrow (x_n-y_n)^2/|x-y|^{n+1}\gtrsim1,\qquad
 \sum_{i,j}g_s^{ij}(x)\partial_{x_i}\varrho\,\partial_{x_j}\varrho=1 .
\]
Thus $y'\mapsto\partial_x\varrho$ parametrizes a patch of the unit ellipsoid
with rank and curvature bounds independent of $s$.
Fix $y_n$. Since $q>2(n+2)/n$, \cite[Theorem~1.2, p.~254, and Sec.~4]{GHI}
applies to both signs, with the normal oriented to give positive curvature.
Changing variables $X=rx$ in the output norm gives, for each smooth localized amplitude $b$,
\[
 \Big\|\int e^{\pm\ii r\varrho(x,y)}b(x,y)v(y)\,dy'\Big\|_{L^q_x}
 \lesssim_\varepsilon r^{-n/q+\varepsilon}\|v(\cdot,y_n)\|_{L^q_{y'}} .
\]
Integrate in $y_n$ by Minkowski and H\"older. In \eqref{eq:distance-kernel} the volume
factor $s^n$ cancels $s^{-n}$, leaving $r^{(n-1)/2}$. Applying this for $j=0,1$
in the first inequality of \eqref{eq:unit-radius}, with $r\approx N$ and $n/q<(n-1)/2$, gives
\[
 \max_k\|G_k v\|_{L^q(B)}
 \lesssim N^{(n-1)/2-n/q+\varepsilon}\|v\|_{L^q(3B)}
 =N^{\sigma_n(q)-\varepsilon}\|v\|_{L^q(3B)} .
\]
Combining this with the $\ell^2$ bound gives
\[
 \|G_{\Lambda,N}v\|_{L^q(B)}^q\le\sum_k\|G_kv\|_{L^q(B)}^q
 \lesssim N^{q\sigma_n(q)-(q-2)\varepsilon}\|v\|_{L^q(3B)}^q .
\]
Sum over $B$ and interpolate with $L^2$ at weight $h_p/h_q$
to get \eqref{eq:highp-short} with $\kappa=2h_p\varepsilon$.
\end{proof}

\begin{proof}[Proof of Proposition~\ref{prop:max-inner} for $p>1$]
For $R<1$ only the finitely many $\lambda_j<1$ contribute. For $1<p<2$ sum the
short times in \eqref{eq:dyadic-radius-br} by \eqref{eq:lowp-short}
since $\delta>(n-1)h_p$. For each $\Lambda$, Lemma~\ref{lem:long-br} gives
\[
 \sum_{N\ge s_0\Lambda}N^{-\delta}\|G_{\Lambda,N}f_\Lambda\|_{r_p}
 \lesssim\sum_{N\ge s_0\Lambda}(\Lambda/N)^\delta\|f_\Lambda\|_p\lesssim\|f_\Lambda\|_p ,
 \qquad r_p=\max\{2,p\}.
\]
For $p\ge2$ include short times by Lemma~\ref{lem:short-br} and
$\sum_N N^{-\kappa}<\infty$. Taking $\ell^{r_p}$ in $\Lambda$ bounds
the remaining supremum in $L^{r_p}(M)\subset L^p(M)$ by
$C\|(\|f_\Lambda\|_p)_\Lambda\|_{\ell^{r_p}}$. At $p=\infty$ use \eqref{eq:smooth-kernel}.
Otherwise Minkowski for $p\le2$ and $\ell^2\subset\ell^p$ for $p\ge2$
bound this by $C\|Tf\|_{L^p(\ell^2)}$, $Tf=(f_\Lambda)_\Lambda$.
By finite overlap the order-zero symbol seminorms of $\sum_{\Lambda\in F}\pm\psi(\lambda/\Lambda)$
are bounded independently of the finite set $F$ and the signs. Hence $\|Tf\|_{L^p(\ell^2)}\lesssim\|f\|_p$
by \cite[Theorem~4.3.1]{FICA}, $L^p$ boundedness of order-zero
pseudodifferential operators and Khintchine's inequality.
\end{proof}

\subsection{The weak \texorpdfstring{$(1,1)$}{(1,1)} bound}
\begin{proof}[Proof of Proposition~\ref{prop:max-inner} for $p=1$]
For $\delta=\delta_n^*(1)>(n-1)/2$, \eqref{eq:short-point} bounds short
times by $C\mathcal Mf$. For $R<1$ only the finitely many $\lambda_j<1$ contribute.

Identify $f$ with the half-density $f\,dV_g^{1/2}$ and let
$\gamma=(n-1)/8$, $X=\mathcal H_{\rm FIO}^{\gamma,4/3}(M)$.
By the embeddings and wave estimate in \cite[(1.3), Theorem~6.1, (6.2)]{LRSY},
\[
 \|v\|_{4/3}\lesssim\|v\|_X\lesssim\|(1+P^2)^\gamma v\|_{4/3},
 \qquad \sup_{|t|\le1}\|\cos(tP)\|_{X\to X}<\infty .
\]
Iterating $\cos(2tP)=2\cos^2(tP)-I$ gives $\|\cos(tP)\|_{X\to X}\lesssim e^{C|t|}$.
Applying \eqref{eq:smooth-kernel} to $(\Lambda^{-2}+v^2)^\gamma\psi(v)$ gives
\[
 \|f_\Lambda\|_X\lesssim \Lambda^{2\gamma+n/4}\|f\|_1=\Lambda^{n/2-1/4}\|f\|_1 .
\]
For dyadic $s\ge s_0$, $s\Lambda\ge2$, \eqref{eq:wave-amplitude} gives
\[
 V_{\Lambda,s}=\Lambda^{-\delta}G_{\Lambda,s\Lambda}f_\Lambda\lesssim \Lambda^{-\delta}\int_{-2}^2|\cos(suP)f_\Lambda|\,du.
\]
Since $\delta\ge n/2-1/6$, this and Lemma~\ref{lem:long-br} give
\[
\|V_{\Lambda,s}\|_1\lesssim e^{2Cs}\Lambda^{-1/12}\|f\|_1,\qquad
 \|V_{\Lambda,s}\|_2\lesssim\|f_\Lambda\|_1\lesssim\|f\|_1 .
\]
For $C_1>24C$ sum the first bound over $\Lambda>e^{C_1s}$ and take the square
sum of the second over the $O(1+s)$ remaining scales. Since $L^2(M)\subset L^1(M)$,
\[
 \big\|\sup_{\Lambda:s\Lambda\ge2} s^{-\delta} V_{\Lambda,s}\big\|_1\lesssim s^{-\delta}(1+s)^{1/2}\|f\|_1 .
\]
Sum over dyadic $s\ge s_0$ using $\delta>1/2$ and apply weak type $(1,1)$ for $\mathcal M$.
\end{proof}

\section{Proof of Proposition~\ref{prop:hyp-lower}}\label{sec:hyperbolic}
We recover the half-wave group on a spectral window and test it on
a translate in hyperbolic space.

\subsection{Recovery from Bochner--Riesz means}
For $s\ge1$, $\chi\in\mathcal S(\R)$, $T\in\R$, $\delta\ge0$ and $f,h\in L^2(M)$,
\begin{equation}\label{eq:packet-moving-recovery}
 |\langle e^{-\mathrm{i}TP}\chi(P-s)f,h\rangle|\lesssim_\chi s^\delta(1+|T|)^{1+\delta}
 \sup_{R>0}|\langle B_R^\delta f,h\rangle|.
\end{equation}
Indeed, expanding first in $(1-\sqrt{1-x})/2$ and then in $x$ gives
\[
 (1+\sqrt{1-x})^{-\delta}=\sum_{j\ge0}d_j x^j,\qquad
 d_j\ge0,\quad \sum_jd_j=1\quad(0\le x\le1),
\]
by monotone convergence at $x=1$. Taking $x=1-\lambda^2/R^2$ for $0\le\lambda<R$ gives
\begin{equation}\label{eq:window-symbol}
 (R-P)_+^\delta=R^\delta\sum_{j\ge0}d_j B_R^{\delta+j}\qquad(R>0).
\end{equation}
For $a>0$ define $\mathcal J_a F$ wherever the integral converges absolutely by
\[
 \mathcal J_a F(x)=\frac1{\Gamma(a)}\int_0^\infty t^{a-1}F(x+t)\,dt .
\]
For $b>0$ the beta integral gives $\mathcal J_a\mathcal J_b F(x)=\mathcal J_{a+b}F(x)$ if $\mathcal J_{a+b}|F|(x)<\infty$.
Let $F(u)=e^{-\mathrm{i}Tu}\chi(u)$, $m=\lfloor\delta\rfloor+2$ and
$\alpha=m-1-\delta\in(0,1]$. Integration by parts gives
\[
 k=(-1)^m \mathcal J_\alpha F^{(m)}
 \quad\Longrightarrow\quad \mathcal J_{1+\delta}k=(-1)^m \mathcal J_m F^{(m)}=F .
\]
Hence
\[
 F(P-s)=\frac1{\Gamma(1+\delta)}
 \int_{-s}^\infty k(u)(u+s-P)_+^\delta\,du .
\]
Let $w(u)=(1+u_+)^\delta$, $r=(1+|T|)^{-1}$. Split $\mathcal J_\alpha$ at $r$
and integrate by parts once for $t>r$. Since $w(u)\le w(u+t)$ and
$t^{\alpha-1}$ is nonincreasing,
\[
 \|wk\|_1\lesssim\sum_{j=0}^1r^{\alpha-j}\|wF^{(m-j)}\|_1
 \lesssim_\chi r^{\alpha-m}=r^{-1-\delta}.
\]
Since $F(P-s)=e^{\mathrm{i}Ts}e^{-\mathrm{i}TP}\chi(P-s)$, \eqref{eq:packet-moving-recovery}
follows from $(u+s)^\delta\le s^\delta w(u)$, \eqref{eq:window-symbol}
and \eqref{eq:order-monotone}.

\subsection{Translation in hyperbolic space}
Use coordinates $(t,Y)$ with $g=dt^2+g_t$ and $dV_g=J_g\,dt\,dY$. For $s\ge1$, $\tau\in\R$ let
\[
 a_\tau=a(t-\tau,Y),\qquad v_\tau=e^{\mathrm{i}s(t-\tau)}J_g^{-1/2}a_\tau,\qquad
 R_\tau=e^{\mathrm{i}s(t-\tau)}\Delta_g(J_g^{-1/2}a_\tau)
\]
for smooth $a$ with $a_\tau$ compactly supported in the chart. Brackets denote replacement of $a$.
Since $\Delta_g t=\partial_t\log J_g$,
\begin{equation}\label{eq:translation-id}
 (P^2-s^2)v_\tau=-2\mathrm{i}s v_\tau[\partial_t a]-R_\tau,\qquad
 (P+s)(\mathrm{i}\partial_\tau-P)v_\tau=R_\tau-\mathrm{i}(P-s)v_\tau[\partial_t a].
\end{equation}
Since $P+s\ge s$, \eqref{eq:translation-id} gives
\begin{equation}\label{eq:lowp-transport}
 s\|(\mathrm{i}\partial_\tau-P)v_\tau\|_2
 \le\|R_\tau\|_2+2\|\partial_t^2 a\|_{L^2(dt\,dY)}+s^{-1}\|R_\tau[\partial_t a]\|_2 .
\end{equation}

\begin{proof}[Proof of Proposition~\ref{prop:hyp-lower}]
Let $2<p<q_c$. In upper half-space coordinates $(z,e^t)$ on the
universal cover, $z\in\R^{n-1}$,
\[
 g=dt^2+e^{-2t}|dz|^2,\quad J_g=e^{-(n-1)t},\quad
 \Delta_g=\partial_t^2-(n-1)\partial_t+e^{2t}\Delta_z .
\]
Choose $a\in C_c^\infty(\R^n)$ with $\|a\|_{L^2(dt\,dz)}=1$ supported
where $|t|+|z|$ is less than the injectivity radius of $M$.
For $\tau\ge0$ periodize $v_\tau$ on $M$. Its support projects injectively as
$d_{\mathbb H^n}((z,e^t),(0,e^\tau))\le e^{-\tau}|z|+|t-\tau|$.
Changing $t$ to $t+\tau$ and using \eqref{eq:lowp-transport} gives, for $1\le q\le\infty$,
\begin{equation}\label{eq:hyp-packet}
 \|v_\tau\|_q=e^{(n-1)\tau(1/2-1/q)}\|v_0\|_q,\qquad
 \|(\mathrm{i}\partial_\tau-P)v_\tau\|_2\lesssim s^{-1}e^{2\tau}.
\end{equation}
By \eqref{eq:translation-id} and \eqref{eq:hyp-packet}, $\|v_\tau\|_2=1$ and $\|(P-s)v_0\|_2\le2\|\partial_ta\|_{L^2(dt\,dz)}+O(s^{-1})$.
Fix large $L$, let $s=Le^{2T}$, $T\ge1$, and $\chi(u)=e^{-(u/L)^2}$.
By $|1-\chi(u)|\le|u|/L$, \eqref{eq:hyp-packet} and Duhamel's formula,
\[
 \|e^{-\mathrm{i}TP}\chi(P-s)v_0-v_T\|_2
 \le L^{-1}\|(P-s)v_0\|_2+Cs^{-1}\int_0^T e^{2\tau}\,d\tau<1/2 .
\]
Under \eqref{eq:conjecture}, \eqref{eq:packet-moving-recovery} and \eqref{eq:hyp-packet} give
\[
 \tfrac12\le|\langle e^{-\mathrm{i}TP}\chi(P-s)v_0,v_T\rangle|
 \lesssim_L s^\delta T^{1+\delta}\|v_0\|_p\|v_T\|_{p'}
 \lesssim_L T^{1+\delta}e^{2(\delta-\sigma_n(p))T}.
\]
Letting $T\to\infty$ gives $\delta\ge\sigma_n(p)$.
\end{proof}

\section{Proof of Proposition~\ref{prop:lowp}}\label{sec:lowp}
Write $\log_b x=(\log x)/(\log b)$ for $x>0$, $b>1$.
Fix $1<p<2$, rational $0<\eps<1/12$ and $0\le\psi\in C_c^\infty(0,1/32)$
equal to one on a fixed interval $I'$ of positive length.
Then choose a sufficiently large multiple $N$ of $40$ depending on $\eps$ and $I'$.
Let $\Lambda$ tend to infinity through powers of $N$ for which $U,V,A,B$ below
are integer powers of $N$. Let $J=\Lambda/U^2$ and $\D=J(\Lambda/U)^{n-1}$.
\begin{equation}\label{eq:tests}
\begin{array}{c|cccc|c}
 & U&V&A&B&\log_\Lambda(\D^{h_p}V/\sqrt\Lambda)\\ \hline
 n=2 &\Lambda^{(1-6\eps)/4}&\Lambda^{1/2-\eps}&\Lambda^{1/2}&\Lambda^\eps
 &(5/4+9\eps/2)h_p-\eps\\
 n=2 &1&\Lambda^{1/3}&\Lambda^{2/3-\eps}&\Lambda^{1/3-\eps}&2h_p-1/6\\
 n\ge3 &1&\Lambda^{(1+\eps)/2}&\Lambda^{1/2-\eps}&A&nh_p+\eps/2
\end{array}
\end{equation}
In every row
\begin{equation}\label{eq:sizes}
 AB=J\Lambda^{-2\eps},\qquad B\le A,\qquad B/V\to0,\qquad AV/\Lambda\le\Lambda^{-\eps/2}.
\end{equation}
Integrate in $s$ over $[\Lambda,\Lambda+J]$.
For $r\in\mathbb N$, $r\ge1$ and $q=\sum_{j=1}^r a_jN^{r-j}$ with integer digits $0\le a_j<N$ let
\begin{equation}\label{eq:digits}
 \check q=\sum_{j=1}^r a_j N^{j-1},\quad
 \cR_{N^r}=\{q:N/10<a_j<N/8\ \forall j\},\quad
 \Q_{N^r}=\cR_{N^r}+\cR_{N^r} .
\end{equation}
Fix $\rho>0$ sufficiently small depending on $N$ and let $\gamma=\rho/100$. For $i=1,2$ let
\begin{align}
 A_1&=A,\qquad A_2=B,\qquad
 d_1(q)=\frac{\gamma q}{4AB},\qquad d_2(q)=\frac{\gamma\check q}{B},\label{eq:phases}\\
 \Psi_i(y)&=\frac1{A_i}\sum_{a,b\in\cR_{A_i}}
 e^{\ii s d_i(a+b)}\psi(A_i y-a-b).\label{eq:profile}
\end{align}
For $y_*=9/40$ let
\begin{equation}\label{eq:massdef}
 \Phi(y)=\begin{cases} y_*+\sqrt N(y^2-y_*^2)&n=2,\\ y&n\ge3,\end{cases}
 \qquad \W=|\Psi_1(y_1)\Psi_2(y_2)|.
\end{equation}
Integrate $\W$ in $dy$ at $(y,\Phi(y))$ for $n=2$, and in $dy_1\,dy_2$ otherwise.
Disjointness for distinct $a+b$ in \eqref{eq:profile} makes $|\Psi_i|$ independent of $s$.

\begin{lemma}\label{lem:sums}
For $|\beta_i|\lesssim V^{-1}$ independent of $s$,
\begin{equation}\label{eq:averages}
 \int\W\gtrsim\Lambda^{-\eps/4},\qquad
 \int|\widehat\Psi_1(s\beta_1)\widehat\Psi_2(s\beta_2)|\,ds\lesssim J/(AB).
\end{equation}
\end{lemma}

For $T>0$, real even $\chi\in C_c^\infty(\R)$ and $F_s=F(s,\cdot)$ let
\begin{equation}\label{eq:operator}
 \T F=\int e^{\ii TP}\widehat\chi(P-s)F_s\,ds,\qquad
 \|\T\|=\sup_{F\ne0}\frac{\|\T F\|_{p'}}{\|\int|F_s|\,ds\|_\infty},
\end{equation}
where $F\in C_c^\infty((\Lambda,\Lambda+J)\times M)$.

\begin{lemma}\label{lem:wave}
For each row of \eqref{eq:tests} there are a smooth closed $(M^n,g)$ and $\chi$ such that
for each large $\Lambda$ one can choose $T\approx\log\Lambda$ with
\begin{equation}\label{eq:local}
 \|\T\|\gtrsim\Lambda^{-9\eps/4}\D^{h_p}V/\sqrt\Lambda .
\end{equation}
\end{lemma}

\begin{proof}[Proof of Proposition~\ref{prop:lowp}]
On $M$ in Lemma~\ref{lem:wave}, weak type $(p,p)$ gives $\|B_*^\delta\|_{p\to1}<\infty$.
For smooth $\phi$, \eqref{eq:packet-moving-recovery} with $\widehat\chi$ gives
\[
 |\langle\T F,\phi\rangle|
 \lesssim\Lambda^\delta(1+T)^{1+\delta}
 \int_M B_*^\delta\phi\Big(\int|F_s|\,ds\Big)\,dV_g .
\]
Hence by \eqref{eq:operator} and \eqref{eq:local},
\[
 \Lambda^{-9\eps/4}\D^{h_p}V/\sqrt\Lambda\lesssim\|\T\|\lesssim_M\Lambda^\delta(1+T)^{1+\delta}.
\]
Let $\Lambda\to\infty$, then $\eps\downarrow0$. The maximum in \eqref{eq:tests} gives $\delta\ge\delta_n^*(p)$ by \eqref{eq:main-small}.
\end{proof}

\subsection{Proof of Lemma~\ref{lem:sums}}
For $y\in\supp\Psi_i\subset(1/5,1/4)$ there is a unique
$q_i\in\Q_{A_i}$ with $0<A_i y-q_i<1/32$. Thus
\begin{equation}\label{eq:psid}
 \Psi_i(y)=e^{\ii s d_i(q_i)}|\Psi_i(y)|,\qquad
 \|\partial_y^k\Psi_i\|_\infty+\|\partial_y^k|\Psi_i|\|_\infty\lesssim_k A_i^k .
\end{equation}

For $a,b\in\cR_{A_i}$, \eqref{eq:digits} gives $a_j+b_j<N/4<N$ for every $j$. Hence
\[
 \check{(a+b)}=\check a+\check b.
\]
Thus $d_i(a+b)=d_i(a)+d_i(b)$ by \eqref{eq:phases}, and \eqref{eq:profile} gives
\begin{equation}\label{eq:square}
 \widehat\Psi_i(v)=\widehat\psi(v/A_i)
 \Big(\frac1{A_i}\sum_{a\in\cR_{A_i}}e^{\ii(s d_i(a)-va/A_i)}\Big)^2 .
\end{equation}

At $v=s\beta_i$ the product of the two sums in \eqref{eq:square} has frequencies
\[
 \xi_{a,b}=\frac{(\gamma-4B\beta_1)a}{4AB}+\frac{\gamma\check b-\beta_2 b}{B},
 \qquad (a,b)\in\cR_A\times\cR_B .
\]
Since $B|\beta_i|=o(1)$ and $a/A,b/B\in(1/10,1/8)$, distinct $b$ give
separation $\gtrsim\gamma/B$ and fixed $b$ gives $\gtrsim\gamma/(AB)$.
Both exceed $1/J$ by \eqref{eq:sizes}. Take $\varphi\in\mathcal S(\R)$ with
$\varphi\ge\mathbf1_{[0,1]}$ and $\supp\widehat\varphi\subset[-1,1]$. Then
\[
 \int|\widehat\Psi_1(s\beta_1)\widehat\Psi_2(s\beta_2)|\,ds
 \lesssim\frac1{(AB)^2}\int_\R\varphi\Big(\frac{s-\Lambda}J\Big)
 \Big|\sum_{a,b}e^{\ii s\xi_{a,b}}\Big|^2ds
 =\frac{J\widehat\varphi(0)|\cR_A||\cR_B|}{(AB)^2}\lesssim\frac J{AB}.
\]

For $n\ge3$, $\int\W=(\int\psi)^2(|\cR_N|/N)^{2\log_N(AB)}$.
For $n=2$ let $I=(.22,.23)$. Start with $|y-y_*|<c/\sqrt N$ so $y,\Phi(y)\in I$. Consider
\[
 Ny,\ N\Phi(y),\ N^2y,\ N^2\Phi(y),\ \ldots,\ By,\ B\Phi(y),\ NBy,\ \ldots,\ Ay .
\]
For each $F$ retain in each surviving interval $K$ the preimages of
all $j+I_0\subset F(K)$, $j\in\Z$, where $I_0=I'$ at $B\Phi(y),Ay$ and $I_0=I$
otherwise. By \eqref{eq:massdef}, $\Phi'=2\sqrt N y$, so the first image length and successive
derivative ratios are $\gtrsim\sqrt N$. Thus $|F(K)|\gtrsim\sqrt N\min\{|I|,|I'|\}\ge4$
and we retain length at least
\[
 \frac{(|F(K)|-2)|I_0|}{\sup_K F'}\ge\tfrac14 |I_0||K|,
 \qquad\sup_K F'\le2\inf_K F'.
\]
Each of the $\log_N(AB)$ digits of $\lfloor Ay\rfloor$ and $\lfloor B\Phi(y)\rfloor$ is $\lfloor Nv\rfloor$ with $v\in I$, a sum
of two digits in $\cR_N$ in $\gtrsim N$ ways. Thus by \eqref{eq:profile} both cases give,
for some $0<c_0<1$ independent of $N$,
\begin{equation*}
 \int\W\gtrsim_N c_0^{\log_N(AB)}\ge(AB)^{-\eps/4}\ge\Lambda^{-\eps/4}
 \qquad(N^{-\eps/4}\le c_0).\tag*{$\square$}
\end{equation*}

\subsection{Reduction to the Helmholtz equation}
To prove Lemma~\ref{lem:wave} fix $0\le\mu\in C_c^\infty(0,1)$ with $\|\mu\|_2=1$ and let
\begin{equation}\label{eq:mu}
 \mu_s=J^{-1/2}\mu((s-\Lambda)/J),\qquad
 \widehat{\mu F}(\tau)=\int e^{-\ii s\tau}\mu_s F_s\,ds,\qquad
 (\mathcal L F)_s=\Ls F_s=\frac{P^2-s^2}{2\ii s}F_s .
\end{equation}
Use the corresponding Laplacian on each piece. Integrate $(\partial_t^2+P^2)\widehat{\mu F/s}=2\ii\widehat{\mu\mathcal L F}$ against
$\cos((t-\tau)P)$ on $[\tau,\infty)$ twice by parts.
Since $\partial_t\widehat{\mu F/s}=-\ii\widehat{\mu F}$,
\begin{equation}\label{eq:duhamel}
 \widehat{\mu F}(\tau)=2\int_\tau^\infty\cos((t-\tau)P)\widehat{\mu\mathcal L F}(t)\,dt .
\end{equation}

We use sums of terms $s^a\int e^{\ii sv(x,\eta)}b(x,\eta)\,d\eta$
with $a$ in a fixed finite set, $v,b$ independent of $s$ and
$\sup_x\int |b(x,\eta)|\,d\eta\lesssim\Lambda^C$, allowing counting measure.
Since $J\ge\sqrt\Lambda$, integration by parts in $s$ gives, for every $k$,
\begin{equation}\label{eq:stime}
 |\tau-v|\gtrsim1+|\tau|\ \text{on }\supp b
 \quad\Longrightarrow\quad
 |\widehat{\mu F}(\tau,x)|\lesssim_k(\Lambda+|\tau|)^{-k}.
\end{equation}
Write $\smallo$ for $O_k(\Lambda^{-k})$ for every $k$.

It suffices to construct $T\approx\log\Lambda$, $E\subset M$ and $H_s,W_s$ with
\begin{align}
 \|\widehat{\mu H}(0)\|_{L^2(E)}&\gtrsim\Lambda^{-\eps/4},
 \qquad V_g(E)\lesssim\D^{-1},\label{eq:input}\\
 \Big\|\int|\mu_s W_s|\,ds\Big\|_\infty&\lesssim\Lambda^{1/2+2\eps}/V,\label{eq:outproduct}\\
 \|\widehat{\mu\mathcal L H}(t)-\widehat{\mu W}(t-T)\|_{L^2((0,\infty)\times M)}
 &\lesssim\Lambda^{-\eps}\log\Lambda ,\label{eq:res}
\end{align}
with $|v|\le C_0$ in $W_s$ and $|v|\le C_0T$ in $\Ls H_s$ for a fixed $C_0>2$.
Indeed, take $\chi=1$ on $[-2C_0,2C_0]$. By \eqref{eq:stime}, in \eqref{eq:duhamel} at
$\tau=0$ we may restrict to $0<t<2C_0T$ and, after \eqref{eq:res}, insert $\chi(t-T)$.
Cauchy--Schwarz and \eqref{eq:operator} give
\[
 \widehat{\mu H}(0)=2\int_\R\chi(t)\cos((T+t)P)\widehat{\mu W}(t)\,dt
 +O_{L^2}(\sqrt T\,\Lambda^{-\eps}\log\Lambda)
 =\T(\mu W)+O_{L^2}(\Lambda^{-\eps/2}).
\]
Here $\|\widehat\chi(P+s)\|_{2\to2}\lesssim_k s^{-k}$ for every $k$.
By \eqref{eq:input},
\[
 \Lambda^{-\eps/4}\lesssim\|\T(\mu W)\|_{L^2(E)}
 \le V_g(E)^{h_p}\|\T(\mu W)\|_{p'},
\]
which gives \eqref{eq:local} by \eqref{eq:outproduct}.

\subsection{Plane waves}
Let $z=(t,x)$, $\e(\alpha)=(\cos\alpha,\sin\alpha)$ and $\theta(y)=\tfrac12\arcsin(2\rho y)$.
For $\alpha'>0$ with $|\alpha|\le\pi/4$ let
\begin{equation}\label{eq:waves}
 \A_\alpha f(z)=\int\sqrt{\frac{s\alpha'(y)}{2\pi}}\,
       e^{\ii s z\cdot\e(\alpha(y))}f(y)\,dy,\qquad
 \alpha_-(y)=\theta(y/U),\quad \alpha_+(y)=\theta(y/V).
\end{equation}
Plancherel at $v=s\sin\alpha(y)$ gives
\begin{equation}\label{eq:planeL}
 \|\A_\alpha f(t,\cdot)\|_2^2=\int\frac{|f(y)|^2}{\cos\alpha(y)}\,dy,\qquad
 s^{-1}\|\nabla_z\A_\alpha f(t,\cdot)\|_2\lesssim\|f\|_2 .
\end{equation}
For $1\le i\le m=\min(2,n-1)$ let $x=x_i$, $c_i=\mathbf1_{\{n\ge3,\,i=1\}}/32$ and $G_0(y)=-c_i\rho y/V$. Let
\begin{equation}\label{eq:two}
 f_i(y)=\begin{cases}
 \Psi_1(y)\Psi_2(\Phi(y))&n=2,\\
 \Psi_i(y)&n\ge3,
 \end{cases}\quad
 \mathcal U_i=\A_{\alpha_-}[e^{\ii sG_0}|f_i|],\quad
 \mathcal V_i=\A_{\alpha_+}[e^{\ii sG_0}f_i].
\end{equation}
With $\mathcal F$ acting in $x_i$, let
\begin{equation}\label{eq:xdef}
 \ell=\frac V{s\rho},\quad \beta_i=\frac{\rho(c_i-x_i)}V,\quad
 X_i(x_i)=\frac{\widehat\Psi_i(s\beta_i)}{\sqrt{2\pi\ell}},
 \qquad \mathcal F X_i(v)=\sqrt\ell\,e^{-\ii c_i v}\Psi_i(\ell v).
\end{equation}
For $v=s\sin\alpha_+(y)$, $\sigma=\sqrt{s^2-v^2}$, we have
$y=\ell v\sigma/s$, $dy/dv=\ell(\sigma^2-v^2)/(s\sigma)$. Hence on $|v|\lesssim s/V$,
\begin{equation}\label{eq:vcomp}
 \begin{aligned}
 \mathcal F\mathcal V_i(t,v)
 &=\sqrt\ell\,e^{\ii(t\sigma-c_i v\sigma/s)}
     \sqrt{1-v^2/\sigma^2}\,f_i(y)\\
 &=\sqrt\ell\,e^{\ii(t\sigma-c_i v)} f_i(\ell v)+O_{L^2_v}(\Lambda^{-\eps}).
 \end{aligned}
\end{equation}
Both terms vanish outside this range. By \eqref{eq:psid} and $|y-\ell v|\lesssim V^{-2}$
the error is $O(A/V^2+c_i s/V^3)$, also after $s^{-1}\partial_t$.
For $n\ge3$, $s-\sigma\lesssim s/V^2\lesssim\Lambda^{-\eps}$, so for bounded $t$,
\begin{equation}\label{eq:outapprox}
 \sum_{k=0}^1s^{-k}\|\partial_t^k(\mathcal V_i-e^{\ii st}X_i)\|_{L^2_{x_i}}\lesssim\Lambda^{-\eps}.
\end{equation}

\subsection{Separation of variables}
Let $\mathcal X(z,y)=z\cdot\e(\theta(y))$. For $\kappa,T_0>0$, $y_0\in\R$ and smooth real $G_-,H$, let
$y_-=y$, $b_-=b=G_-'(y)/\rho$ and
\begin{equation}\label{eq:change}
 y_+=\kappa y+y_0,\qquad G_+(y_+)=G_-(y)+T_0+\rho H(y),\qquad
 b_+=\frac{b+H'(y)}{\kappa},
\end{equation}
so $b_+=G_+'(y_+)/\rho$. With $u=1/2+\rho y$ and $\tau=t+x$,
\begin{equation}\label{eq:line}
 \begin{aligned}
 \mathcal X&=(\tau\sqrt u+(t-x)\sqrt{1-u})/\sqrt2,\\
 \partial_y(\mathcal X+G_-)=0\quad&\Longleftrightarrow\quad
 x=\frac{\tau}{2}\Big(1-\sqrt{\frac{1-u}{u}}\Big)-b\sqrt{2(1-u)} .
 \end{aligned}
\end{equation}

\begin{lemma}\label{lem:rect}
Fix compact $y,b$ intervals and end lines $\tau_\pm=t_\pm+x_\pm=\tau_\pm^0$.
For small $\rho$ and sufficiently large $T_0$, each map \eqref{eq:change} admits a rectangle with smooth metric,
Euclidean in $z_\pm=(t_\pm,x_\pm)$ near the matching intervals, and an integral
\begin{equation}\label{eq:one}
 E_s=\sqrt s\int e^{\ii s\Theta(\sigma,q,y,\xi)}a_0(\sigma,q,y,\xi)\,d\xi,\qquad
 \sup_y\|\Ls E_s(\cdot,y)\|_2\lesssim s^{-1},
\end{equation}
where $(\sigma,q)$ are rectangle coordinates and $\Theta,a_0$ are smooth with $a_0$ compactly
supported in $\xi$. Near the two ends the contributions from $\Theta_\xi=0$, $\pm\xi>0$, are
\begin{equation}\label{eq:match}
 \begin{aligned}
 E_s^-&=\sqrt{\theta'(y)}\,e^{\ii s\mathcal X(z_-,y)}+O_{H^1}(1),\\
 E_s^+&=-\ii\sqrt{\kappa\theta'(y_+)}\,
 e^{\ii s(\mathcal X(z_+,y_+)+T_0+\rho H(y))}+O_{H^1}(1).
 \end{aligned}
\end{equation}
On the boundary $\nabla_{\xi,y}(\Theta+G_-)=0$ only at these ends with the indicated
signs and \eqref{eq:line} for $(z_\pm,y_\pm,b_\pm)$. Any finite list of maps admits a common $T_0$.
\end{lemma}

\begin{proof}
Take $g=m_0(d\sigma^2+dq^2)$, $m_0=\varphi(r)+\beta(q)$ with $\sigma=\sigma(r)$ increasing. Let
\[
 u_\pm=\tfrac12+\rho y_\pm,\qquad c_-=1,\quad c_+=1/\kappa,\qquad
 \beta_\pm=c_\pm u_\pm-u,\quad \varphi_\pm=c_\pm-\beta_\pm .
\]
Both $\beta_\pm$ are constant by \eqref{eq:change}.
For small $\rho$ the range $I_u$ of $u$ allows $u_0,v_0,\varphi_0>0$ with
\[
 -\min_\pm\beta_\pm<u_0<\min I_u\le\max I_u<v_0^2<\varphi_0<\min_\pm\varphi_\pm .
\]
Take $T_0\gg R\gg1+|\tau_-^0|+|\tau_+^0|$, $(R_-,R_+)=(2R,5R)$ and $(Q_-,Q_+)=(-T_0/v_0,2R)$.
Use the rectangle $u_0\le r\le6R$, $\tau_-\ge\tau_-^0$, $\tau_+\le\tau_+^0$, where
\[
 (\tau_\pm,t_\pm-x_\pm)=\sqrt{2c_\pm}\big(q-Q_\pm,\ \pm(r-R_\pm)\big).
\]
Take $\beta$ smooth monotone with $\beta=\beta_\pm$ for $\pm q\ge1$. Let $\varphi(r)=r$ up to
$\varphi_0$, extend smoothly with $\varphi\ge\varphi_0$ thereafter and take
$\varphi=\varphi_\pm$, $\sigma=r$ for $|r-R_\pm|\le R$. Then $m_0>0$. Let
\[
 a=\sqrt{|\varphi-u|},\quad k=\sqrt{u+\beta},\quad
 L(r)=\int_u^r a\,d\sigma,\quad
 S_0(q)=L(R_-)+\int_{Q_-}^q k\,dq,\quad S_\pm=S_0\pm L .
\]
For $r\ge u$, $(\partial_\sigma S_\pm,\partial_q S_\pm)=(\pm a,k)$. At the two ends,
\[
 S_-=\mathcal X(z_-,y),\qquad S_+=\mathcal X(z_+,y_+)+I,\qquad I=S_0(Q_+)+L(R_+).
\]
Initially take $\sigma=r$. Since $\beta_-=0$, $I=T_0\sqrt u/v_0+I_0(u)$ with $I_0$ independent of $T_0$.
Extend $\rho H((u-1/2)/\rho)-I_0(u)$ from $I_u$ to $h_0\in C_c^\infty(u_0,v_0^2)$.
For $\chi_2$ smooth and convex with $\chi_2(v)=v_+$ when $|v|\ge1$, let
\[
 Q(u)=\chi_2\big(T_0(1-\sqrt u/v_0)+h_0(u)\big),\qquad u\ge u_0 .
\]
For large $T_0$, $Q=T_0+\rho H-I$ on $I_u$, $Q=0$ near $[\varphi_0,\infty)$
and $Q''\ge0$ since $\chi_2'\ge0$ and $T_0/(4v_0u^{3/2})+h_0''>0$.
Let $\sigma(r)=r+\pi^{-1}\int_\R Q'(r+t^2)\,dt$.
Then $\sigma'\ge1$. Integrating by parts in both copies of $L$ increases $I$ by
\[
 -\int_u^{\varphi_0}\frac{\sigma(r)-r}{\sqrt{r-u}}\,dr
 =-\frac1\pi\int_{\R^2}Q'(u+|\xi|^2)\,d\xi=Q(u).
\]
Thus $I=T_0+\rho H(y)$ on $I_u$.

Let $\zeta=\sgn(L)|3L/2|^{2/3}$. Near $r=u$,
\[
 \zeta=(r-u)\Big(\frac32\int_0^1 t^{1/2}\sigma'(u+t(r-u))\,dt\Big)^{2/3}.
\]
Thus $\zeta$ is smooth, $\zeta_\sigma>0$ and $\zeta\zeta_\sigma^2=\varphi-u$.
In \eqref{eq:one} take
\begin{equation}\label{eq:airy}
 \Theta=S_0+\xi\zeta-\xi^3/3,\qquad
 a_0=e^{-\ii\pi/4}\sqrt{\frac{\rho}{2\pi k\zeta_\sigma}}\,\chi_3(\xi)
\end{equation}
with $\chi_3\in C_c^\infty(\R)$ equal to one near all real roots of $\xi^2=\zeta$.
Plancherel at frequency $-s\zeta$ gives $\|E_s\|_2\lesssim1$. Write $a_*=(k\zeta_\sigma)^{-1/2}$.
Since $\Delta_g=m_0^{-1}(\partial_\sigma^2+\partial_q^2)$,
\[
 \partial_\sigma(a_*^2\zeta_\sigma)=\partial_q(a_*^2k)=0,\qquad
 \Theta_\sigma^2+\Theta_q^2-m_0=-\zeta_\sigma^2\Theta_\xi .
\]
Hence $(\Delta_g+s^2)E_s=(\Delta_g a_*/a_*)E_s+\smallo$ by integration by parts
in $\xi$, since $\Theta_\xi\ne0$ on $\supp\chi_3'$. This gives \eqref{eq:one}.
At $\xi=\pm\sqrt\zeta$ for $\zeta>0$ the phase is $S_\pm$ and $\Theta_{\xi\xi}=-2\xi$.
Stationary phase before and after one spatial derivative gives \eqref{eq:match} since
\[
 \frac{\rho}{2a(R_\pm)k(Q_\pm)}
 =\frac{\rho}{c_\pm\cos(2\theta(y_\pm))}=\frac{\theta'(y_\pm)}{c_\pm}.
\]

For $r>u$ we have
\[
 \partial_q S_{\pm,u}=\frac1{2k},\quad \partial_\sigma S_{\pm,u}=\mp\frac1{2a},\quad
 S_{\pm,u}+b=c_\pm^{-1}\big(\rho^{-1}\mathcal X_y(z_\pm,y_\pm)+b_\pm\big),
\]
the last identity holding at each corresponding end for $|r-R_\pm|\le R$ by \eqref{eq:change}.
Thus \eqref{eq:line} gives one zero there. The opposite sign has none since
$S_{+,u}=S_{-,u}$ at $r=u$. Monotonicity in $q$ gives $S_{+,u}+b<0<S_{-,u}+b$
at $6R$, and $\zeta<0$ at $u_0$.
\end{proof}

\subsection{The phases of the two sums}
Let $c=c_i$, $\eta_l=\mathbf1_{\{n=2\text{ or }l=i\}}$ for $l=1,2$.
By \eqref{eq:psid} and \eqref{eq:two}, $f_i=e^{\ii sd}|f_i|$ with
$d=\eta_1d_1(q_1)+\eta_2d_2(q_2)$ on
\begin{equation}\label{eq:cells}
 |Ay-q_1|<1/32,\qquad |B\Phi(y)-q_2|<1/32,\qquad
 (q_1,q_2)\in\Q_A\times\Q_B .
\end{equation}
For $n\ge3$ we have $A=B$ and $q_1=q_2$.

\begin{lemma}\label{lem:digits}
A fixed finite set of rectangles from Lemma~\ref{lem:rect} realizes on \eqref{eq:cells} the map
\begin{equation}\label{eq:target}
 (y/U,-c/V,G_0)\longmapsto(y/V,-c,G_0+j_iT_0+d)
\end{equation}
in $j_i\approx\log\Lambda$ steps independent of the digits.
\end{lemma}

\begin{proof}
Omit $T_0$ at each step. For $q\in\Q_{N^r}$ in \eqref{eq:digits} and $\iota=\pm1$ let
\begin{equation}\label{eq:F}
 F_{q,\iota}(y,b)=(N^ry-\iota q,(b+\check q)/N^r).
\end{equation}
Read the digits $a$ from left to right, or in reverse order with $\widetilde H$ for the inverse.
\[
 (y',b')=(Ny-\iota a,(b+a)/N),\qquad
 H(y)=ay,\quad \widetilde H(y')=-a(y'+\iota a)/N.
\]

At $(y,-c/V)$ add $\Phi(y)/4$ to $b$ using \eqref{eq:change} with $\kappa=1$, $y_0=0$, $H'=\Phi/4$.
Let $\mathsf L(y,b)=(y/4,4b)$ with $H=0$. For $j=0,1$ let $\iota=1-2j\eta_2$. By \eqref{eq:phases} and \eqref{eq:F},
\begin{equation}\label{eq:conjugate}
 \begin{aligned}
 \mathsf T_j&=F_{\check q_2,\iota}^{-1}\mathsf L
 (F_{q_1,-1}^{-1}F_{q_1,1})^{j\eta_1},\\
 \mathsf T_j(y,b)&=(v_j,4Bb-q_2),\qquad
 v_j=\frac{y/4+\check q_2}{B}-\frac{2jd}{\gamma}.
 \end{aligned}
\end{equation}
Let $\mathsf R_k(y,b)=(y,b+k)$ with $H(y)=ky$.
Since $\mathsf R_k$ fixes $v_j$, the phases of $\mathsf T_j$ and its inverse cancel. Thus
\[
 \mathsf T_j^{-1}\mathsf R_k\mathsf T_j(y,b)=(y,b+k/(4B)),
 \qquad G_+-G_-=\rho k v_j .
\]
Take $k=(-1)^j\gamma/(2\rho)$ for $j=0,1$ in that order, then undo the
initial addition. By \eqref{eq:conjugate} both variables return and the phase increases by $\gamma(v_0-v_1)/2=d$.

In forward order each \eqref{eq:F} starts with $|b|<1/10$ and ends with
$|N^ry-\iota q|<1/10$. Indeed \eqref{eq:cells}, \eqref{eq:sizes} and $1/5<y,\Phi(y)<1/4$ give
\[
 \left|\frac{\Phi(y)}4-\frac cV\right|+\frac{|k|}{4B}<\frac1{10},
 \quad\frac{y+2|y-q_1/A|}4<\frac1{10},
 \quad |B\Phi(y)-q_2|+\frac{4cB}V+|k|<\frac1{10}.
\]
Since $a<N/4$, induction backwards in $y$ and forwards in $b$ gives
$|Ny-\iota a|=|y'|\le1/3$ and $|Nb'-a|=|b|\le1/3$.

For each occurrence of the full map \eqref{eq:F} or its inverse take a separate flat strip
$-1\le\tau\le\rho^{-2}$ or $-\rho^{-2}\le\tau\le1$, respectively.
At a critical point \eqref{eq:line} gives
\begin{equation}\label{eq:read}
 -x=b+O(\rho)\quad(\tau=\pm1),\qquad
 \pm\rho x=y+O(\rho)\quad(\tau=\pm\rho^{-2}).
\end{equation}
For each digit $a$ in a strip let
\[
 I_\pm(a)=\{\tau=\pm\rho^{-2},\ |\pm N\rho x-\iota a|<2/5\},\quad
 J_\pm(a)=\{\tau=\pm1,\ |-Nx-a|<2/5\}.
\]
In each strip reuse one rectangle per digit to join $I_+(a)$ to $J_-(a)$ for the forward map
or $J_+(a)$ to $I_-(a)$ for the inverse (Figure~\ref{fig:rectangles}(b)).
Take the errors in \eqref{eq:read} below $1/(30N)$. In the scaled coordinates
$\pm N\rho x$ and $-Nx$ each crossing is at least $2/5-1/3-1/30=1/30$ from the endpoints. The intervals are disjoint for distinct digits and avoid
$|x|<1/8$ at $|\tau|=1$ and $|\rho x|<1/8$ at $|\tau|=\rho^{-2}$.
Join strips there by \eqref{eq:change}. For two successive maps take $H(y)=H_1(y)+H_2(y_+)$
with $y_+$ from the first map. For the identity take $\kappa=1$, $y_0=H=0$.

On separate strips use $F(y,b)=(Ny,b/N)$ for the dilations
\[
 F^{\log_N U}(y/U,-c/V)=(y,-c/V),\qquad
 F^{-\log_N V}(y,-c/V)=(y/V,-c),
\]
since $cU=c$. At $|\tau|=\rho^{-2}$ use $|\rho x|<2/(5N)$ for repetitions
($|y|\le1/(3N)$ before each forward step) and $1/6<|\rho x|<1/3$ to connect to the other strips.
For $c=0$ use $|x|<1/8$ at $|\tau|=1$ and cut off only the first and last visits.
For $c>0$ at $\tau=1$ return through $|x|<c/4$ and extend $|x-c|<c/8$
to $t=3/2$, since $|b|\le c/N$ before the final visit and $b=-c$ on it.
If $n=2$ and $U=1$, cross the initial strip once. For $n\ge3$ start at $\tau=4$.

For fixed $N,\rho$ the strips, rectangles and common $T_0$ in Lemma~\ref{lem:rect}
are independent of $\Lambda$. Counting visits in \eqref{eq:conjugate} and its inverses gives
\[
 j_i=\log_N(UV)+4\eta_1\log_N A+4\log_N B+O(1)\approx\log\Lambda .\qedhere
\]
\end{proof}

We call the flat regions before the first and after the last map in \eqref{eq:target}
the \emph{entry} and \emph{exit}, respectively. Figure~\ref{fig:rectangles} shows the leading terms with $\mathcal U_i,\mathcal V_i$
as in \eqref{eq:two}.

\begin{figure}[ht]
\centering
\begin{tikzpicture}[x=1cm,y=1cm,>=stealth,font=\small,
  flow/.style={postaction={decorate},decoration={markings,
    mark=at position .50 with {\arrow[scale=1.45]{stealth}}}},
  box/.style={draw=black!65,line width=.48pt},
  ray/.style={draw=blue!65!black,line width=1.08pt,flow},
  turn/.style={line width=1.05pt,rounded corners=7pt,flow},
  port/.style={line width=2.6pt,line cap=butt}]
\node at (3.62,5.15) {(a) One rectangle};
\fill[blue!8] (.46,1.12) rectangle (1.02,2.68);
\fill[blue!8] (6.24,3.24) rectangle (6.80,4.56);
\draw[box] (.46,.46) rectangle (6.80,4.56);
\draw[->,black!80] (.46,.46)--(.46,4.92) node[left,black] {$r$};
\draw[->,black!80] (.46,.46)--(7.18,.46) node[below,black] {$q$};
\node[left] at (.46,.46) {$u_0$};
\draw[densely dashed,black!55] (.46,1.01)--(6.8,1.01);
\node[left] at (.46,1.01) {$u$};
\node at (3.55,3.99) {$G_+(y_+)-G_-(y)=T_0+\rho H(y)$};
\draw[ray] (.46,2.02)--(1.02,1.72)
  .. controls (1.82,1.29) and (2.28,1.01) .. (3.10,1.01);
\draw[ray] (3.10,1.01) .. controls (4.30,1.01) and (5.32,2.28) ..
  (6.24,3.30)--(6.8,3.92);
\foreach \x/\y in {.46/2.02,3.10/1.01,6.80/3.92}
  \fill[blue!65!black] (\x,\y) circle (1.6pt);
\node[anchor=west] at (.55,3.01) {$(y_-,b_-)$};
\node[anchor=east] at (6.72,2.09) {$(y_+,b_+)$};
\node[blue!65!black] at (1.98,1.88) {$S_-$};
\node[blue!65!black] at (4.42,2.03) {$S_+$};
\begin{scope}[shift={(11.75,0)}]
\node at (0,5.15) {(b) Forward and inverse maps};
\foreach \h/\lft/\rgt/\limA/\limB in
  {3.63/J_-/I_+/-1/\rho^{-2},1.08/I_-/J_+/-\rho^{-2}/1}{
  \begin{scope}[shift={(0,\h)}]
    \draw[box,fill=black!2] (-3.19,-.563) rectangle (3.19,.563);
    \node at (0,.20) {$\limA\le\tau\le\limB$};
    \draw[->,line width=.72pt] (-1.15,-.18)--(1.15,-.18);
    \foreach \sg/\dig/\ink in {1/a/blue!65!black,-1/a'/red!58!black}{
      \draw[turn,\ink] (3.19,\sg*.293)--(3.69,\sg*.293)--(3.69,\sg*.961)
        --(-3.69,\sg*.961)--(-3.69,\sg*.293)--(-3.19,\sg*.293);
      \foreach \xx in {-3.19,3.19}
        \draw[port,\ink] (\xx,\sg*.176)--(\xx,\sg*.410);
      \node[anchor=west,\ink] at (-3.07,\sg*.293) {$\lft(\dig)$};
      \node[anchor=east,\ink] at (3.07,\sg*.293) {$\rgt(\dig)$};
    }
  \end{scope}}
\end{scope}
\end{tikzpicture}
\par\smallskip
$\displaystyle
\underbrace{\vphantom{(}\mathcal U_i}_{\text{entry}}
\quad\xrightarrow{\quad j_i\text{ steps in }\eqref{eq:target}\quad}\quad
\underbrace{(-\ii)^{j_i}e^{\ii s j_i T_0}\mathcal V_i}_{\text{exit}}$
\caption{(a) The shaded ends are flat. The branches $S_{\pm,u}+b=0$ meet at $r=u$.
(b) The outer arrows show the rectangles reused for digits $a$ and $a'$.}
\label{fig:rectangles}
\end{figure}

\subsection{Propagation in two dimensions}
Glue opposite sides along the paired intervals of Lemma~\ref{lem:digits} by the identity
in $(\tau,x)$, where $g=(d\tau-dx)^2+dx^2$. Remove the interval endpoints and unpaired edges.
Since $d\tau(\e(\theta(y)))=\sqrt{2u}>0$, the endpoint bounds following \eqref{eq:read}
allow fixed flat collars around the crossings. By \eqref{eq:line} we can truncate each strip
at a fixed $|x|$ beyond all its crossings.

Let $T_i=j_iT_0$ and fix small $a>0$.
Let $\chi_-$ rise smoothly from zero to one at the entry and $\chi_+$ fall smoothly from one to zero
at the exit. Choose transverse cutoffs $\vartheta_\pm$ equal to one near \eqref{eq:line}.

\begin{lemma}\label{lem:join}
There is a smooth compactly supported $u_{i,s}$ satisfying
\begin{equation}\label{eq:err}
 \|\Ls u_{i,s}-\vartheta_-[\Ls,\chi_-]\mathcal U_i
 -(-\ii)^{j_i}e^{\ii sT_i}\vartheta_+[\Ls,\chi_+]\mathcal V_i\|_2
 \lesssim\Lambda^{-\eps}\log\Lambda .
\end{equation}
\end{lemma}
\begin{proof}
On each interval $C$ in \eqref{eq:cells} let $(\mathcal Y_j,b_j,G_j)$ be the triple after $j$ maps
in \eqref{eq:target}. Then $\mathcal Y_j$ is affine and
\begin{equation}\label{eq:slopes}
 G_j'=\rho b_j\mathcal Y_j',\qquad V^{-1}\le \mathcal Y_j'\le A,\qquad
 |\partial_y^k b_j|\lesssim_k A^k .
\end{equation}
Indeed $G_0'=-c\rho/V$ and $cU=c$. In \eqref{eq:conjugate}, $1/(4B)\le\mathcal Y_j'\le A$
and the coefficient of $\Phi$ in $b_j$ is at most $B$ in modulus. Use \eqref{eq:change} and \eqref{eq:sizes}.

In the rectangle for step $j+1$ take
\begin{equation}\label{eq:sum}
 (-\ii)^j\int_C\sqrt{\frac{s\mathcal Y_j'}{2\pi}}\,E_s(\cdot,\mathcal Y_j)e^{\ii sG_j}|f_i(y)|\,dy .
\end{equation}
In the adjacent strips replace $E_s(\cdot,\mathcal Y_j)$ by
$\sqrt{\theta'(\mathcal Y_j)}e^{\ii s\mathcal X(z,\mathcal Y_j)}$.
On each visit cut off the wave near unused boundary portions. In each paired collar
extend both expressions $u,v$ across the interval in the flat chart. Joining them by
$\vartheta u+(1-\vartheta)v$ with a fixed smooth cutoff adds $[\Ls,\vartheta](u-v)$.
Sum over $C$ and all visits.

Let $\Theta_j=\Theta(\sigma,q,\mathcal Y_j,\xi)+G_j$ and
$\nabla_j=(\partial_\xi,(\mathcal Y_j')^{-1}\partial_y)$.
In the rectangle interior use \eqref{eq:one}. On the supports of cutoff derivatives
away from the prescribed crossings, and for the opposite branch of \eqref{eq:match}
in the end collars, Lemma~\ref{lem:rect}, \eqref{eq:read} and \eqref{eq:slopes} give
\[
 |\nabla_j\Theta_j|\gtrsim1,\qquad
 |\nabla_j^k\nabla_j\Theta_j|\lesssim_k(AV)^k,\qquad
 e^{\ii s\Theta_j}=\frac{\nabla_j\Theta_j\cdot\nabla_j}{\ii s|\nabla_j\Theta_j|^2}e^{\ii s\Theta_j}.
\]
Indeed $\nabla_j\Theta_j=(\Theta_\xi,\Theta_y+\rho b_j)$ with derivatives evaluated
at $\mathcal Y_j$. In strips omit $\xi$ and use \eqref{eq:line}.
The intervals $C$ have disjoint interiors and $|f_i|$ vanishes near their endpoints.
Thus $\sum_C\|\partial_y^k |f_i|\|_{L^1(C)}\lesssim_k A^k$ by \eqref{eq:psid} and \eqref{eq:two}.
After $k$ integrations by parts in \eqref{eq:one} and \eqref{eq:sum}, the total $L^2$ error
from these regions is at most
\[
 C_k s\sqrt A\,\log\Lambda\,(AV/s)^k,\qquad AV/s\le\Lambda^{-\eps/2}
\]
by \eqref{eq:sizes}. This gives $\smallo$.

At matched ends use \eqref{eq:match} and $\kappa\mathcal Y_j'=\mathcal Y_{j+1}'$ in \eqref{eq:sum}.
By \eqref{eq:one} and $\|[\Ls,\vartheta]w\|_2\lesssim s^{-1}\|w\|_{H^1}$,
the remaining errors in \eqref{eq:err} are bounded by
\[
 s^{-1}\sqrt{sA}\,\|f_i\|_1\log\Lambda
 \lesssim\Lambda^{-\eps}\log\Lambda .
\]
Finally \eqref{eq:target} and $e^{\ii sd}|f_i|=f_i$ give \eqref{eq:err}.
\end{proof}

\subsection{The last wave on a surface}
Let $n=2$. In Lemma~\ref{lem:join} take $\chi_+$ decreasing on $-2a<t<-a$
and $\vartheta_+=\vartheta_1(x_1)$ supported near zero.
Choose $\zeta_0\in C_c^\infty(-a,a)$ equal to one near zero. Let
\begin{equation}\label{eq:Y}
 \beta_2=\frac{t\rho^2}{2\sqrt N V^2},\qquad
 Y_s(t)=\zeta_0(t)\frac{e^{\ii s\beta_2\Phi(0)}\widehat\Psi_2(s\beta_2)}{4\pi\sqrt N s\ell^2}.
\end{equation}
Since $s\beta_2=t/(2\sqrt N s\ell^2)$, $Bs\ell^2\lesssim\Lambda^{-\eps}$ and
$|\widehat\Psi_2(v)|\lesssim_k(1+|v|/B)^{-k}$ by \eqref{eq:square}, Fourier inversion gives
\begin{equation}\label{eq:Yhat}
 \widehat Y_s(u)=\Psi_2(\Phi(0)-2\sqrt N s\ell^2u)+\smallo .
\end{equation}

For $|t|\le2a$ solve $\Ls Z_s=e^{\ii st}X_1Y_s$ with zero data at $t=a$ by
\begin{equation}\label{eq:exit}
 \mathcal F Z_s(t,v)=-\frac{2\ii s}{\sigma}\mathcal F X_1(v)
 \int_t^a \sin((q-t)\sigma)e^{\ii sq}Y_s(q)\,dq,\qquad \sigma=\sqrt{s^2-v^2},
\end{equation}
extended by zero off $\supp\mathcal F X_1$. For $t<-a$ this equals
\[
 \frac s\sigma\mathcal F X_1(v)
 \big(e^{\ii t\sigma}\widehat Y_s(\sigma-s)-e^{-\ii t\sigma}\widehat Y_s(-\sigma-s)\big).
\]
By $2s\ell^2(s-\sigma)=(\ell v)^2+O(V^{-2})$, \eqref{eq:Yhat}, \eqref{eq:massdef} and \eqref{eq:psid},
\[
 \widehat Y_s(\sigma-s)=\Psi_2(\Phi(\ell v))+O(B/V^2),\qquad
 \widehat Y_s(-\sigma-s)=\smallo .
\]
Thus \eqref{eq:xdef} and \eqref{eq:vcomp} give
$\sum_{k=0}^1s^{-k}\|\partial_t^k(Z_s-\mathcal V_1)\|_{L^2_{x_1}}\lesssim\Lambda^{-\eps}$
on $\supp\chi_+'$. After $v=y/\ell$ the phases in \eqref{eq:exit} are linear in $s$.
On $\supp\vartheta_1'$ we have $|\partial_y(x_1 y/\ell\pm(q-t)\sigma)|\gtrsim s/V$,
so each integration by parts gains $AV/s$ by \eqref{eq:psid}. Consequently
\begin{equation}\label{eq:surface}
 \Ls\big((1-\chi_+)\vartheta_1 Z_s\big)
 =\vartheta_1 e^{\ii st}X_1Y_s-\vartheta_1[\Ls,\chi_+]\mathcal V_1+O_{L^2}(\Lambda^{-\eps}).
\end{equation}

\subsection{Products in dimensions three and higher}
Let $n\ge3$. Use \eqref{eq:duhamel} with the Dirichlet Laplacian on a compact
surface containing $\supp u_{i,s}$ in its interior. In \eqref{eq:sum} the phases
are $O(T_i)$ by \eqref{eq:change} and \eqref{eq:airy}. Thus \eqref{eq:stime} restricts
both time variables to $[-C_1T_i,C_1T_i]$ for large $C_1$ up to $\smallo$.
Young's inequality, Plancherel, \eqref{eq:err} and \eqref{eq:planeL} give
\begin{equation}\label{eq:young}
 \|\mu_s u_{i,s}\|_{L^2(ds\,dV_g)}
 \lesssim T_i\|\mu_s\Ls u_{i,s}\|_{L^2(ds\,dV_g)}+\smallo\lesssim T_i .
\end{equation}

Let $w'\in\R^{n-3}$ and $0\le\psi_1\in C_c^\infty(\{|w'|<1/8\})$ be nonzero.
Omit $w'$ and take $\psi_1=1$ if $n=3$. Take $\vartheta_+=\vartheta_i(x_i)$ supported near
$c_i$, with $\supp\vartheta_1\subset\{|x_1-c_1|<c_1/8\}$.
Let $\chi_+$ decrease on $1<t<3/2$ for $i=1$ and on $-2a<t<-a$ for $i=2$.
Take products with Euclidean boxes in $w_1=(y_2,w')$, $w_2=(x_1,w')$ and let
\begin{equation}\label{eq:amp}
 h_1(w_1)=|\Psi_2(y_2)|\psi_1(w'),\qquad
 h_2(w_2)=\vartheta_1(x_1)X_1(x_1)\psi_1(w').
\end{equation}
For $L=\Lambda^{(1-\eps)/2}$, \eqref{eq:psid}, \eqref{eq:xdef} and $A=B,\ A+\ell^{-1}\lesssim L$
give $\|\partial_{w_i}^\alpha h_i\|_2\lesssim_\alpha L^{|\alpha|}$.
Thus the extra term in $\Ls(u_{i,s}h_i)$ satisfies, by \eqref{eq:young},
\begin{equation}\label{eq:extra}
 \|\mu_s u_{i,s}\Delta_{w_i}h_i/(2s)\|_{L^2(ds\,dV_g\,dw_i)}
 \lesssim (L^2/\Lambda)T_i\lesssim\Lambda^{-\eps}\log\Lambda .
\end{equation}
By \eqref{eq:outapprox} and $2\ii s[\Ls,\chi_+]=-2\chi_+'\partial_t-\chi_+''$,
\begin{equation}\label{eq:exitprod}
 \vartheta_i[\Ls,\chi_+]\mathcal V_i h_i
 =-\chi_+'e^{\ii st}
 \begin{cases}
 |\Psi_2|h_2&i=1,\\
 \vartheta_2 X_2h_2&i=2
 \end{cases}
 +O_{L^2}(\Lambda^{-\eps}).
\end{equation}

We connect an initial wave $H_s^0$ to $\mathcal U_1 h_1$ and $e^{\ii st}|\Psi_2|h_2$ to $\mathcal U_2 h_2$.
With $u\in\R^k$, $\Omega(u)\in S^k$, let
\[
 (y_i,w_i)=(u,w''),\qquad
 a_i(y_i,w_i)=e^{\ii sG_0(y_i)}|f_i(y_i)|h_i(w_i),\qquad
 M_\Omega=(\partial_u\Omega)^\top\partial_u\Omega .
\]
Define
\begin{equation}\label{eq:sphere}
 \A_\Omega a_i(Z,w'')=\Big(\frac{s}{2\pi}\Big)^{k/2}
 \int e^{\ii sZ\cdot\Omega(u)}(\det M_\Omega(u))^{1/4} a_i(u,w'')\,du .
\end{equation}
On $1\le r\le3$ use $g=dr^2+g_r$, Euclidean in $(Z,w'')=(r\Omega(u),w'')$ at both ends.
At $1\le r\le3/2$ take
\begin{equation}\label{eq:sourcewave}
 \begin{aligned}
 i=1:\ & k=n-1,\quad \omega(u)=(u,\sqrt{1-|u|^2}),\quad
 \Omega=\omega,\quad H_s^0=\A_\omega a_1,\\
 i=2:\ & k=0,\quad \Omega=1,\quad r=t,\qquad \A_\Omega a_2=e^{\ii st}|\Psi_2|h_2 .
 \end{aligned}
\end{equation}
At $5/2\le r\le3$ take $k=1$, $\Omega=\e\circ\theta$ for both $i$, so
$\A_\Omega a_i=\mathcal U_i h_i$ by \eqref{eq:waves} and $U=1$.
Continue the flat coordinates to $\tau=4$. Between the ends interpolate
$g_r=\operatorname{diag}(r^2 M_\Omega,I)$ smoothly by convex combination.
With $J_g=\sqrt{\det g_r}$, let $U_s=e^{\ii sr}J_g^{-1/2}a_i$. By \eqref{eq:translation-id} and $s/V\lesssim L$,
\[
 \|\Ls U_s\|_2=(2s)^{-1}\|\Delta_g(J_g^{-1/2}a_i)\|_2\lesssim L^2/s .
\]

At either end, also after $s^{-1}\partial_r$, we have
\begin{equation}\label{eq:station}
 \A_\Omega a_i(r\Omega(u),w'')=e^{-\ii\pi k/4}U_s+O_{L^2}(L^2/s).
\end{equation}
This is exact for $k=0$. Otherwise set $v=L(\widetilde u-u)$ in \eqref{eq:sphere}.
After removing $sr$ the phase is $(s/L^2)\varphi(v)$, where
\[
 \varphi=rL^2(\Omega(u)\cdot\Omega(\widetilde u)-1),\quad
 \varphi''(0)=-rM_\Omega(u),\quad
 |\nabla\varphi|=rL|(\partial_u\Omega)(\widetilde u)^\top\Omega(u)|\gtrsim|v|
\]
on $|u|,|\widetilde u|<1/2$. Higher phase derivatives are bounded, as are the
$v$ derivatives of the amplitude in $L^2_{w''}$ by \eqref{eq:psid} and \eqref{eq:amp}.
Stationary phase on $|v|\le2$ and integration by parts on $|v|\ge1$ give \eqref{eq:station}
since $J_g=r^k\sqrt{\det M_\Omega}$.
For $k>0$ use an angular cutoff equal to one on $|u|\le2/5$ and supported in $|u|<1/2$.
On its derivative support $|\widetilde u-u|\ge1/40$ since $|\widetilde u|\le3/8$ on
$\supp a_i$ by \eqref{eq:psid} and \eqref{eq:amp}. Each integration by parts gains $L/s$.
In $w''$ use fixed compactly supported cutoffs equal to one near $\supp a_i$.

Use complementary radial cutoffs at both ends, with $\chi_-$ rising on $5/2<r<3$
in \eqref{eq:err}. For $w=\A_\Omega a_i-e^{-\ii\pi k/4}U_s$ and a radial cutoff $\chi$,
\[
 2\ii s[\Ls,\chi]w=-2\chi'\partial_r w-(\chi''+\chi'\partial_r\log J_g)w,
 \qquad \|[\Ls,\chi]w\|_2\lesssim L^2/s
\]
by \eqref{eq:station}. On $1<t=r<3/2$ identify $(t,x_1,y_2,w')$ with $(r,y_2,x_1,w')$.
By \eqref{eq:sourcewave} the leading term for $i=1$ in \eqref{eq:exitprod} cancels with that of
\[
 [\Ls,1-\chi_+](e^{\ii st}|\Psi_2|h_2)
 =\chi_+'e^{\ii st}|\Psi_2|h_2+O_{L^2}(s^{-1}).
\]
The constant factors from the two connections are $e^{-\ii\pi(n-2)/4}$ and $e^{\ii\pi/4}$.

\subsection{Conclusion of the proof of Lemma~\ref{lem:wave}}
After these identifications the fixed cutoffs keep all supports in the interior
of a single compact smooth domain $M_0$ independent of $\Lambda$.
Near $\partial M_0$, away from the supports, make the metric $du^2+g_{\partial M_0}$
in the inward normal coordinate $u$. Gluing two copies of $M_0$ along $\partial M_0$
gives the smooth closed manifold $(M,g)$ of Lemma~\ref{lem:wave}, since the same formula
holds for signed $u$. Extend the functions by zero to the second copy.

For $n=2$ let $H_s^0=\mathcal U_1$, $h_1=1$. For $n\ge3$ let $Y_s=-\chi_+'$
for $i=2$ in \eqref{eq:exitprod}. Let $T=\sum_i T_i$.
By \eqref{eq:err} and \eqref{eq:station}, normalize the sum $H_s$ to start with $\nu H_s^0$
and end with factor $e^{\ii sT}$, where $\nu=\ii^{\sum_i j_i}e^{\ii\pi\max(n-3,0)/4}$.
By \eqref{eq:surface} or \eqref{eq:exitprod} the last term of $\Ls H_s$ is $e^{\ii sT}W_s$, where
\begin{equation}\label{eq:last}
 W_s=\vartheta_m e^{\ii st}X_mY_s h_m,\qquad
 |W_s|\lesssim\frac{\Lambda}{UV}
 |\widehat\Psi_1(s\beta_1)\widehat\Psi_2(s\beta_2)|.
\end{equation}
Indeed use \eqref{eq:xdef} and \eqref{eq:Y} with $U^2=V^3/\Lambda$ for $n=2$,
and \eqref{eq:amp} with $U=1$ otherwise. Since $|\beta_i|\lesssim V^{-1}$,
\eqref{eq:averages}, \eqref{eq:mu} and \eqref{eq:sizes} give \eqref{eq:outproduct} by
\[
 \int|\mu_sW_s|\,ds\lesssim\frac{\Lambda\sqrt J}{UVAB}=\frac{\Lambda^{1/2+2\eps}}V .
\]

In the initial flat chart let $(z_n,z')=(t,x_1)$, $\omega'=\sin\alpha_-(y)$ for $n=2$ and
$(z_n,z')=(Z_n,Z')$, $\omega'=u$ otherwise, where $Z=(Z',Z_n)$. Let $z_0=(c_1\rho/V,0,\ldots,0)$.
By \eqref{eq:two} and \eqref{eq:sourcewave} the phase divided by $s$ and its stationary set are
\begin{equation}\label{eq:entry}
 v=z_n\sqrt{1-|\omega'|^2}+(z'-z_0)\cdot\omega',\qquad
 z'-z_0=z_n\omega'/\sqrt{1-|\omega'|^2}.
\end{equation}
Let $\chi_0$ rise on $-1/2<z_n<-1/4$, taking $\chi_-=\chi_0$ for $n=2$.
For $-1/2\le z_n\le1/3$ take a smooth cutoff $\vartheta_0(z'-z_0)$ supported in the ball of
radius $1/4$ and equal to one on the ball of radius $2/9$.
On $1/3<z_n<1/2$ switch smoothly to the strip cutoff or, for $n\ge3$, to
$\vartheta_0((z'-z_0)/(2z_n))$. By \eqref{eq:psid}, \eqref{eq:amp} and \eqref{eq:sourcewave}, $|\omega'|\le2/5$. Both cutoffs equal one near \eqref{eq:entry} since
$|\omega'|/(2\sqrt{1-|\omega'|^2})\le1/\sqrt{21}<2/9$. Off that neighborhood the angular gradient is $\gtrsim1/U$,
so each integration by parts gains $AU/s\le\Lambda^{-\eps/2}$.

Thus \eqref{eq:err}, \eqref{eq:surface}, \eqref{eq:extra}--\eqref{eq:exitprod} and \eqref{eq:station} give
\[
 \big\|\mu_s\big(\Ls H_s-e^{\ii sT}W_s-\nu\vartheta_0[\Ls,\chi_0]H_s^0\big)\big\|_{L^2(ds\,dV_g)}
 \lesssim\Lambda^{-\eps}\log\Lambda .
\]
On $\supp(\vartheta_0\chi_0')$, \eqref{eq:entry} gives $v\le-\sqrt{21}/20+1/10<-1/8$.
Thus Plancherel and \eqref{eq:stime} give \eqref{eq:res}.
The phases $v$ in $\Ls H_s$ and $W_s$ are $O(T)$ and $O(1)$, respectively,
by \eqref{eq:change}, \eqref{eq:sum}, \eqref{eq:exit} and \eqref{eq:last}.

Finally, for small $b_0>0$ let
\[
 E=\{|z_n|\le b_0/J,\ |z'-z_0|\le b_0 U/\Lambda\},\qquad V_g(E)\approx\D^{-1}.
\]
On $E$, $|\omega'|\le1/U$ gives $|sv-\Lambda z_n|\le 2J|z_n|+2(\Lambda/U)|z'-z_0|\le4b_0$.
Removing $e^{\ii sv}$ in \eqref{eq:two} and \eqref{eq:sourcewave} leaves nonnegative factors, so
\[
 \operatorname{Re}\big(e^{-\ii\Lambda z_n}\widehat{\mu H^0}(0)\big)
 \gtrsim (J\Lambda^{n-1}/U)^{1/2}\int\W .
\]
Only surfaces have returns to $E$. Their phases $jT_0+\mathcal X((t,x_1),N^jy/U)\ge T_0/2$ for $j\ge1$
contribute $\smallo$ by \eqref{eq:stime}. Since $V_g(E)J\Lambda^{n-1}/U\approx U^{n-2}=1$,
\eqref{eq:averages} gives \eqref{eq:input}.\hfill$\square$

\section{Counterexamples to the Lusin conjecture}\label{sec:l2}
We prove Theorem~\ref{th:main}(vi) by constructing large spectral partial sums
on strips of $\mathbb T^2$.
For an interval $I\subset\mathbb T$ and real $b\in C^\infty(\mathbb T^2)$ let
\[
 \begin{gathered}
 S_I=I\times\mathbb T,\quad \pi_1(x,\theta)=x,\quad \nabla=(\partial_x,\partial_\theta),\quad
 g_b=e^b(dx^2+d\theta^2),\quad dV_{g_b}=e^b\,dx\,d\theta,\\
 \Delta=\partial_x^2+\partial_\theta^2,\quad \Delta_{g_b}=e^{-b}\Delta,\quad
 B_R^0=B_R^0(g_b)=\mathbf1_{[0,R^2)}(-\Delta_{g_b}).
 \end{gathered}
\]
Use flat norms, inner products and measures unless indicated, with
$\|h\|_{C^s}=\max_{|\alpha|\le s}\|\partial^\alpha h\|_\infty$.

\begin{proposition}\label{prop:l2-block}
Let $I\subset\mathbb T$ be an open interval, $s\ge2$ an integer and
$0<\varepsilon<1/4$. For arbitrarily large $a$ there exist $r>0$ and
real-valued $h\in C_c^\infty(S_I)$, $u\in L^2(S_I)$, both extended by zero, with
\[
 \|h\|_{C^s}<\varepsilon,\qquad
 |\pi_1(\supp\nabla h)|<\varepsilon|I|,\qquad
 \|u\|_2\le\varepsilon\sqrt{|I|}.
\]
If $\|b-h\|_{C^0(S_I)}<r$, then for an absolute $c_*>0$,
\begin{equation}\label{eq:l2-stable}
 \big|\{(x,\theta)\in S_I:\max_{a\le R\le 2a}|(B_R^0-B_a^0)u(x,\theta)|\ge1\}\big|
 \ge c_*|I| .
\end{equation}
\end{proposition}

\begin{proof}[Proof of \eqref{eq:l2-counterexample}]
Fix an integer $s_0\ge2$ and $0<\varepsilon_0=r_0<1/4$ so that
$\|b\|_{C^{s_0}}<\varepsilon_0$ suffices for the given neighborhood.
At step $j\ge1$ take $s_j=s_0+j$ and $0<\varepsilon_j<\tfrac12\min(\varepsilon_{j-1},r_{j-1})$.
Choose finitely many disjoint open intervals $I$ of total length $\ge1/2$
outside $\bigcup_{k<j}\pi_1(\supp\nabla h_k)$.
On each $S_I$ the sum $\sum_{k<j}h_k$ is a constant $c_{j,I}$.
Apply Proposition~\ref{prop:l2-block} with $s_j,\varepsilon_j$ to get
$h_{j,I},u_{j,I},r_{j,I}$, choosing $a$ successively so that
$a_{j,I}=e^{-c_{j,I}/2}a>j$ and all $[a_{j,I},2a_{j,I}]$ are disjoint.

Set $r_j=\min_I r_{j,I}$ and $h_j=\sum_I h_{j,I}$. Then
$\|h_j\|_{C^{s_j}},|\pi_1(\supp\nabla h_j)|\le\varepsilon_j$.
Since $\sum_j\varepsilon_j<\varepsilon_0$, length $>3/4$ remains at every step
and $b=\sum_jh_j$ converges in $C^\infty$ with $\|b\|_{C^{s_0}}<\varepsilon_0$.
For $c=c_{j,I}$ we have $\|b-c-h_{j,I}\|_{C^0(S_I)}\le\sum_{k>j}\varepsilon_k<r_j$.
Thus $B_R^0(g_{b-c})=B_{e^{-c/2}R}^0(g_b)$ gives \eqref{eq:l2-stable} with $a=a_{j,I}$ for $g_b$.

Write $a=a_{j,I}$ in each summand. The projections $B_{2a}^0-B_a^0$ preserve real functions
and have mutually orthogonal ranges in $L^2(g_b)$. Since $e^b\approx1$,
\[
 f=\sum_{j,I}j(B_{2a}^0-B_a^0)u_{j,I},\qquad
 \|f\|_{L^2(g_b)}^2\lesssim\sum_j j^2\varepsilon_j^2<\infty .
\]
For $a=a_{j,I}$ and $a\le R\le2a$,
\[
 2\sup_{r\ge j}|B_r^0f|\ge|(B_R^0-B_a^0)f|=j|(B_R^0-B_a^0)u_{j,I}|.
\]
By \eqref{eq:l2-stable} the sets $\{\sup_{r\ge j}|B_r^0f|\ge j/2\}$ have
measure $\ge c_*/2$ and decrease to the set in \eqref{eq:l2-counterexample}.
For $n>2$ and $z\in\mathbb T^{n-2}$,
$B_R^0(g_b\oplus |dz|^2)(f\otimes1)=(B_R^0(g_b)f)\otimes1$.
\end{proof}

\subsection{Large partial sums}
Fix $I,s,\varepsilon$ as in Proposition~\ref{prop:l2-block}. For an integer $N\ge4$ let
$A_N(z)=\prod_{i=1}^N(z-i)$. By Rolle's theorem
$A_N'(z)=N\prod_{j=1}^{N-1}(z-\mu_j)$ with $j<\mu_j<j+1$.
For $c_{ij}=(i-\mu_j)^{-1}$, logarithmic differentiation gives
\begin{equation}\label{eq:zero-sum}
 \sum_i c_{ij}=-\frac{A_N'(\mu_j)}{A_N(\mu_j)}=0,\qquad
 \sum_j c_{ij}=\frac{A_N''(i)}{A_N'(i)}=2\sum_{k\ne i}\frac1{i-k}.
\end{equation}
For distinct $i,k,l$ the cyclic sum of $1/((i-k)(i-l))$ vanishes. Thus \eqref{eq:zero-sum} gives
\begin{equation}\label{eq:large-rows}
 \sum_i\Big(\sum_j c_{ij}\Big)^2=4\sum_{i\ne k}\frac1{(i-k)^2}\lesssim N,\qquad
 \sum_{j<i}c_{ij}\ge\sum_{j<i}\frac1{i-j}\gtrsim\log N\quad(i>N/2).
\end{equation}

Let $\phi_m(\theta)=\sqrt2\cos(2\pi m\theta)$ for integers $m\ge1$.
Divide the middle quarter of a lift of $I$ into $N$ intervals of length $4w=|I|/(4N)$ with
centers $x_1<\cdots<x_N$. Let $J_i=\{|x-x_i|<3w/2\}$. Use zero extensions.
With $I,s,\varepsilon,N$ fixed let $\Lambda\in\mathbb N$ tend to infinity and $\tau=\Lambda^{-s-3}$.

\begin{lemma}\label{lem:order}
There are $E\approx\Lambda^2$, real $h,V_j\in C_c^\infty(S_I)$ and real
$L^2(J_i)$-normalized $p_i$ such that
\[
 \|h\|_{C^s}=o(1),\quad
 |\pi_1(\supp\nabla h)|<\varepsilon|I|,\quad
 p_i(x)\ge(6w)^{-1/2}\quad (|x-x_i|\le w/2).
\]
For $1\le j<N$,
\begin{equation}\label{eq:quasi}
 Z_j=\phi_\Lambda\sum_i c_{ij}p_i,\qquad
 \|V_j-Z_j\|_2=o(1),\qquad
 \|(-\Delta-Ee^h-\tau\mu_j)V_j\|_2=o(\tau).
\end{equation}
\end{lemma}

\begin{proof}[Proof of Proposition~\ref{prop:l2-block}]
Using Lemma~\ref{lem:order}, set $a=\sqrt E$, $R_i=\sqrt{E+i\tau}<2a$
and $r=\tau^2$. For $\|b-h\|_{C^0(S_I)}<r$, \eqref{eq:quasi} gives
\[
 \|(-\Delta_{g_b}-E-\tau\mu_j)V_j\|_{L^2(g_b)}
 \lesssim o(\tau)+E\tau^2+\tau\|1-e^b\|_{C^0(S_I)}=o(\tau).
\]
Since $|\mathbf1_{[E,R_i^2)}(\lambda)-\mathbf1_{\{j<i\}}|
\le|\lambda-E-\tau\mu_j|/(\tau\operatorname{dist}(\mu_j,\mathbb Z))$,
the spectral theorem gives an $o(1)$ error in $L^2(g_b)$ for $V_j$, hence also for
$Z_j$ by \eqref{eq:quasi}. Restricting to $S_I$, where $e^b\approx1$, gives
\begin{equation}\label{eq:partial}
 (B_{R_i}^0-B_a^0)Z_j=\mathbf1_{\{j<i\}}Z_j+o_{L^2(S_I)}(1).
\end{equation}
By disjointness of the $J_i$ and \eqref{eq:large-rows},
$u=c\varepsilon\sqrt{|I|/N}\sum_j Z_j$ satisfies $\|u\|_2\le\varepsilon\sqrt{|I|}$
for a small absolute $c>0$. On $|x-x_i|\le w/2$, $|\phi_\Lambda|\ge1/2$, $i>N/2$,
\eqref{eq:large-rows} and \eqref{eq:partial} give
\[
 |(B_{R_i}^0-B_a^0)u|\ge
 c\varepsilon\sqrt{|I|/N}\,p_i|\phi_\Lambda|\sum_{j<i}c_{ij}-|\mathcal E_i|
 \ge c'\varepsilon\log N-|\mathcal E_i|,\quad \|\mathcal E_i\|_{L^2(S_I)}=o(1).
\]
These sets have total measure $\gtrsim Nw\approx |I|$. Choose $N$ so $c'\varepsilon\log N>2$.
Since $\sum_i|\{|\mathcal E_i|>1\}|=o(1)$, \eqref{eq:l2-stable} follows.
\end{proof}

\subsection{Two angular modes}
\begin{proof}[Proof of Lemma~\ref{lem:order}]
Let $E=4\pi^2\Lambda^2$, $k=\sqrt{E-4\pi^2(\Lambda-1)^2}$ and $d=\varepsilon w$.
Fix a nondecreasing $\chi\in C^\infty(\R)$ equal to zero on $(-\infty,0]$ and one on $[1,\infty)$.
Let $\psi(r)=\int_0^r\chi((u-w)/d)\,du$ and $r_i=|x-x_i|$.
Extend the middle half of $I$ to the right by $\ell\in[0,|I|/16]$ to obtain $J$.
For $t=\operatorname{dist}(x,\partial J)$ let
\begin{equation}\label{eq:potential}
 Q=\begin{cases}
 \sqrt\Lambda\,\psi'(r_i)^2-\Lambda^{1/4}\psi''(r_i)+\tau i\,\chi((2w-r_i)/d)&r_i\le2w,\\
 \sqrt\Lambda+(2k^2-\sqrt\Lambda)\chi(2-t/d)&x\in J,\ \min_i r_i>2w,\\
 2k^2\chi(1-t/d)&x\notin J.
 \end{cases}
\end{equation}
Let $H=-\partial_x^2+Q$. With $C>0$ chosen for normalization, \eqref{eq:potential} gives on $J_i$
\begin{equation}\label{eq:wells}
 p_i=C e^{-\Lambda^{1/4}\psi(r_i)},\qquad
 \|p_i\|_2=1,\qquad C\ge(3w)^{-1/2},\qquad Hp_i=\tau i p_i .
\end{equation}

Solve $Hy_\pm=k^2y_\pm$ on $J$ with $y_\pm=e^{k(t-d)}$ for $t\le d$ at the right and left ends,
respectively. On $[x_N+2w,\sup J-2d]$, $y_\pm''+\nu^2y_\pm=0$ with $\nu=\sqrt{k^2-\sqrt\Lambda}$.
At $\sup J-2d$, increasing $\ell$ from $0$ to $\pi/\nu$ negates $(y_-,y_-')$ and fixes
$(y_+,y_+')$ by \eqref{eq:potential}. By continuity $y_-y_+'-y_-'y_+=0$ for some $\ell$, giving
\begin{equation}\label{eq:end-y}
 Hy=k^2y\quad\text{on }J,\qquad y=C_\pm e^{k(t-d)}\quad(0<t\le d),\qquad y\not\equiv0.
\end{equation}
Scale $y$ so $y^2+(y'/k)^2=1$ at $x_1$. Solve $Hv=k^2v$ with $(kv,v')=(-y'/k,y)$ there.
On $J\cap\{t\ge2d\}$ we have
\begin{equation}\label{eq:two-modes}
 yv'-y'v=1,\qquad |y|+|y'|/k+k|v|+|v'|\lesssim1,\qquad
 \|y\|_{L^\infty(J)}\lesssim k .
\end{equation}
For $z=y,kv$ apply Gronwall to $|(z'^2+k^2z^2)'|=|2Qzz'|\lesssim z'^2+k^2z^2$
since $|Q|\lesssim k$ there. At either end $t$ increases inwards. For $0<t\le2d$,
\eqref{eq:potential} gives $Q_t\le0$, so
\[
 \partial_t\big(y_t^2+(k^2-Q)y^2\big)=-Q_t y^2\ge0,\qquad
 y_t^2+(k^2-Q)y^2\le\big[y_t^2+(k^2-Q)y^2\big]_{t=2d}\lesssim k^2 .
\]
Where $Q\le k^2$ this gives $|y_t|\lesssim k$, hence $|y|\lesssim k$ by integration.
Where $Q\ge k^2$, $(y^2)_{tt}=2y_t^2+2(Q-k^2)y^2\ge0$ and \eqref{eq:end-y}
give $(y^2)_t\ge0$, yielding the same bound.

Let $\chi_i(x)=\chi((x-x_i)/d)$. Extending each quotient by zero off $J_i$, define
\begin{equation}\label{eq:coupling}
 \kappa=\Lambda^{3/4},\qquad \beta=\sum_i\frac{\chi_i''v+2\chi_i'v'}{p_i},\qquad
 W=2\kappa\beta\cos(2\pi(2\Lambda-1)\theta).
\end{equation}
Since $p_i=C$ and $v''=(\tau i-k^2)v$ on $\supp\chi_i'$, \eqref{eq:two-modes}--\eqref{eq:coupling}
give $\|\partial_x^m\beta\|_\infty\lesssim_m k^m$. Thus by \eqref{eq:potential},
\begin{equation}\label{eq:metric6}
 h=\log\big(1-(Q+\tau W)/E\big),\quad
 \|h\|_{C^s}\lesssim\frac{\Lambda+\tau\kappa\Lambda^s}E,\quad
 |\pi_1(\supp\nabla h)|\le(5N+4)d<\varepsilon|I|.
\end{equation}

Fix $j$. Let $S=\sum_i c_{ij}p_i$, $F=v\sum_i c_{ij}\chi_i$. On $J_i$ define $a_i$ by
\begin{equation}\label{eq:primitive}
 a_i(x_i)=0,\qquad p_i(x)^2a_i'(x)=\int_{\inf J_i}^x p_i(u)^2\,du
 -\chi_i(x)-\chi_i'(x)y(x)v(x).
\end{equation}
For $r_i\ge d$, \eqref{eq:wells} and \eqref{eq:primitive} give
$|p_i^2a_i'|=\int_{r_i}^{3w/2}p_i(x_i+u)^2\,du\le 3wp_i^2$.
For $r_i<d$ use $p_i=C$ and \eqref{eq:two-modes}. Thus $|a_i|+|a_i'|\lesssim1$.
By \eqref{eq:zero-sum}, $\supp F\subset[x_1,x_N+d]$. Since $1+(yv)'=2yv'$ by \eqref{eq:two-modes},
differentiation using \eqref{eq:wells}, \eqref{eq:coupling} and \eqref{eq:primitive} gives
\begin{equation}\label{eq:corrections}
 (H-k^2)F=-\beta S,\qquad (H-\tau i)(p_i a_i)=-(p_i^2a_i')'/p_i=\beta y-p_i\quad\text{on }J_i .
\end{equation}
Let $\zeta_{J'}=\chi(4\operatorname{dist}(x,\partial J')/d-1)$ on $J'$. For $(J',f)=(J_i,p_i),(J_i,p_i a_i),(J,y)$,
\eqref{eq:wells}--\eqref{eq:two-modes} and $\psi(3w/2-d/2)>w/8$ give
\begin{equation}\label{eq:cut6}
 \|(1-\zeta_{J'})f\|_2+\|2\zeta_{J'}'f'+\zeta_{J'}''f\|_2\lesssim e^{-c\Lambda^{1/4}} .
\end{equation}

Let $L=-\Delta+Q-E$ and
\begin{equation}\label{eq:four-modes}
 \begin{aligned}
 G&=\kappa\beta S\phi_{3\Lambda-1}-\beta y\phi_{3\Lambda-2},\\
 V_j&=\sum_i\zeta_{J_i}p_i(c_{ij}+\tau a_i)\phi_\Lambda
  +(\tau\kappa F-\zeta_J y/\kappa)\phi_{\Lambda-1}-\tau G/(8E).
 \end{aligned}
\end{equation}
By \eqref{eq:two-modes} and \eqref{eq:cut6}--\eqref{eq:four-modes}, $\|V_j-Z_j\|_2\lesssim k/\kappa+\tau\kappa=o(1)$.
For $m=3\Lambda-1,3\Lambda-2$, $4\pi^2m^2-9E=O(\Lambda)$. Since $S$ is constant on
each $\supp\chi_i'$, \eqref{eq:two-modes}--\eqref{eq:coupling} give
$\|(L-8E)G\|_2\lesssim\kappa(k^2+\Lambda)$.
By $2\cos\alpha\cos\gamma=\cos(\alpha+\gamma)+\cos(\alpha-\gamma)$, $(i-\mu_j)c_{ij}=1$,
\eqref{eq:wells}--\eqref{eq:end-y}, \eqref{eq:coupling} and \eqref{eq:corrections}--\eqref{eq:four-modes},
\begin{equation}\label{eq:cancel6}
\begin{aligned}
 WV_j&=\kappa\beta S\phi_{\Lambda-1}-\beta y\phi_\Lambda+G+O_{L^2}(\tau\kappa^2),\\
 (L/\tau-\mu_j)V_j&=(\mu_j\zeta_J y/\kappa-\kappa\beta S)\phi_{\Lambda-1}
 +\beta y\phi_\Lambda-LG/(8E)+O_{L^2}(\tau\kappa).
\end{aligned}
\end{equation}
Adding the two lines of \eqref{eq:cancel6} and using \eqref{eq:metric6} gives \eqref{eq:quasi}, since
\[
 \tau^{-1}\|(-\Delta-Ee^h-\tau\mu_j)V_j\|_2
 \lesssim k/\kappa+\kappa/\Lambda+\tau\kappa^2=o(1).\qedhere
\]
\end{proof}

\appendix

\section{Bochner--Riesz means on the round sphere}\label{app:sphere}
We deduce the Bochner--Riesz conjecture on $S^n$ from Euclidean
local smoothing using the Penrose transform and the $\pi$-periodicity
of the $L^p$ norm of the shifted half-wave evolution. For earlier uses of periodicity and local smoothing see
\cite[Sec.~7, (7.5) and Proposition~7.3]{MSS}
and \cite[(2.15)--(2.17) and Sec.~5]{Denson}.

Sogge \cite{Sogge86} proved the Bochner--Riesz conjecture on the round $S^2$.
For higher-dimensional spheres see Guth, Hickman and Iliopoulou
\cite[p.~257]{GHI} for the reduction to oscillatory integrals and
Guo, Wang and Zhang \cite[Corollary~1.8]{GWZ} for improved estimates for the spherical distance phase.

For maximal estimates see Mockenhaupt, Seeger and Sogge
\cite[Theorem~7.1]{MSS} on $S^2$, Clerc \cite{Clerc} on $S^3$
and Ahmedov \cite{Ahmedov} on $S^n$ for radii restricted to eigenfrequencies.
At $\delta=\delta_n(1)$, $B_*^\delta$ fails to be of weak type $(1,1)$
on $S^3$ \cite{CF} and more generally on $S^n$ \cite{CFZ}.

The Lusin conjecture holds for zonal $f\in L^2(S^n)$
\cite[Theorem~1.3]{Meaney03}. For general $f\in L^2(S^n)$,
$B_R^0 f\to0$ almost everywhere on any open set where $f$ vanishes
\cite{Bastis,ColTen,Meaney84}.

Sogge's local smoothing conjecture \cite{Sogge91} asserts that
for $2\le p<\infty$, $\varepsilon>0$ and $v\in C_c^\infty(\R^n)$,
\begin{equation}\label{eq:euclwave}
 \|e^{\mathrm{i}tD}v\|_{L^p([1,2]\times\R^n)}
 \lesssim_{p,\varepsilon}
 \|(1+D^2)^{(\delta_n(p)+\varepsilon)/2}v\|_p .
\end{equation}

\begin{theorem}\label{th:sphere}
Assume \eqref{eq:euclwave}. On the unit round sphere $S^n$, $n\ge2$,
\eqref{eq:conjecture} holds for $1\le p\le\infty$ and $\delta>\delta_n(p)$.
\end{theorem}

\begin{proof}
By Theorem~\ref{th:main}\textup{(i)}, duality and interpolation with $L^2$
it suffices to treat $2n/(n-1)\le p<q_c$.
Only constants contribute for $R<1$. For $R\ge1$ let
\[
 A=\sqrt{P^2+(n-1)^2/4},\qquad
 \lambda=\sqrt{R^2+(n-1)^2/4},\qquad u=\eta(P/\lambda)f,
\]
where $\eta\in C_c^\infty((-2,2))$ is even and equals one on $[-1,1]$.
By \eqref{eq:smooth-kernel}, $\|u\|_p\lesssim\|f\|_p$.
Choose $\delta_n(p)<b<\min(1,\delta)$. We claim that for $0<a\le\pi/4$,
\begin{equation}\label{eq:roundwave}
 \int_{a\le |t|\le 2a}\|e^{\mathrm{i}tA}u\|_p\,dt
 \lesssim_b a(1+a\lambda)^b\|u\|_p .
\end{equation}

In polar coordinates $(r,\omega)$ about any pole on $S^n$, let
$\Omega=\cos t+\cos r$ and $\Omega_0=1+\cos r$. For $|t|+r<\pi$,
use Penrose's coordinates \cite[Lecture~I, p.~567]{Penrose64} and let
\[
 (\tau,y)=\Omega^{-1}(\sin t,\sin r\,\omega),\qquad
 G(\tan(r/2)\omega)=\Omega_0^{(n-1)/2}u(r,\omega).
\]
By \cite[(A.2)--(A.4), (A.14) and Proposition~A.4]{NOST},
\[
 e^{\mathrm{i}tA}u(r,\omega)=\Omega^{-(n-1)/2}(e^{\mathrm{i}\tau D}G)(y),\qquad
 d\tau\,dy=\Omega^{-n-1}dt\,dV_{S^n}.
\]
At $t=0$, $\Omega_0=2/(1+|y|^2)$, $g=\Omega_0^2\,dy^2$ and
$|\nabla_y\log\Omega_0|\le1$. Thus
$|\nabla_y G|\lesssim\Omega_0^{(n-1)/2}(|u|+\Omega_0|\nabla_g u|)$.
Since $(n-1)p/2\ge n$, $u=\eta(P/(2\lambda))u$ and \eqref{eq:smooth-kernel} give
\[
 \|G\|_p+\lambda^{-1}\|\nabla_yG\|_p
 \lesssim\|u\|_p+\lambda^{-1}\|\nabla_g u\|_p\lesssim\|u\|_p .
\]
Apply \eqref{eq:euclwave} and its conjugate with $\varepsilon=b-\delta_n(p)$
to $G(a\,\cdot)$. Scaling and Sobolev interpolation give
\begin{align*}
 \int_{a\le|\tau|\le2a}\|e^{\mathrm{i}\tau D}G\|_p^p\,d\tau
 &\lesssim a^{n+1}\|(1+D^2)^{b/2}[G(a\,\cdot)]\|_p^p\\
 &\lesssim a\|G\|_p^{(1-b)p}
  (\|G\|_p+a\|\nabla_y G\|_p)^{bp}
 \lesssim a(1+a\lambda)^{bp}\|u\|_p^p .
\end{align*}
Smooth truncations of $G$ converge in $W^{1,p}(\R^n)$ and the corresponding
spherical data converge in $L^2(S^n)$ by dominated convergence.
Unitarity of $e^{\mathrm{i}tA}$ identifies the limit on $r<\pi/4$, $|t|\le\pi/2$,
where $\Omega\approx1$ and $|\tau|\approx|t|$. Sum over a finite cap cover
and dyadic scales comparable to $a$, then apply H\"older in $t$ to get \eqref{eq:roundwave}.

On degree $k$ harmonics $P^2=k(k+n-1)$, so $A=k+(n-1)/2$. Hence
$e^{\mathrm{i}\pi A}u(x)=e^{\mathrm{i}\pi(n-1)/2}u(-x)$.
Thus $\|e^{\mathrm{i}tA}u\|_p$ is $\pi$-periodic. Also $1-P^2/R^2=(\lambda/R)^2(1-A^2/\lambda^2)$, so
\[
 B_R^\delta f=B_R^\delta u=(\lambda/R)^{2\delta}F_\delta(A/\lambda)u .
\]
For $|t|\le\pi/2$, \eqref{eq:bessel-amplitudes} and $\delta>0$ give
\[
 \sum_{j\in\mathbb Z}\lambda|\widehat F_\delta(\lambda(t+j\pi))|
 \lesssim\lambda(1+\lambda|t|)^{-1-\delta}.
\]
With $a=2^{-j}\pi/4$, $j\ge0$, Fourier inversion and \eqref{eq:roundwave} give
\[
 \|B_R^\delta f\|_p
 \lesssim\int_{-\pi/2}^{\pi/2}\lambda(1+\lambda|t|)^{-1-\delta}
 \|e^{\mathrm{i}tA}u\|_p\,dt
 \lesssim\|u\|_p\sum_a\lambda a(1+\lambda a)^{b-1-\delta}
 \lesssim\|f\|_p .
\]
The dyadic sum converges since $b<\delta$.
\end{proof}

\end{document}